\documentclass[preprint,11pt]{elsarticle}
\usepackage{color}
\usepackage{graphicx,amsmath,amsfonts,amssymb,amscd,amsthm,mathrsfs}
\usepackage[T1]{fontenc}
\usepackage[utf8]{inputenc}
\usepackage{mathtools, bm,enumitem,placeins}
\usepackage[colorlinks=true,allcolors=blue]{hyperref}
\allowdisplaybreaks[4]
\newtheoremstyle{kai}
{3pt}{3pt}{\itshape}{}{\bfseries}{.}{.5em}{}
\newtheoremstyle{kaiup}
{3pt}{3pt}{}{}{\bfseries}{.}{.5em}{}
\makeatletter
\def\EquationsBySection{\def\theequation
{\thesection.\arabic{equation}}%
\@addtoreset{equation}{section}}
\def\qed{\hfill\vrule width4pt height8pt depth0pt}

\let\ps@pprintTitle\ps@plain
\EquationsBySection
\makeatother

\theoremstyle{kai}
\newtheorem{theorem}{Theorem}
\newtheorem{corollary}{Corollary}
\newtheorem{lemma}{Lemma}
\newtheorem{definition}{Definition}
\newtheorem{remark}{Remark}
\theoremstyle{kaiup}

\renewenvironment{proof}{\par\noindent{\bf Proof.}\ }{\qed\par}
\newcommand{\Cd}[1]{{}^{C}_{t_{0}}\!D_{t}^{#1}}
\newcommand{\Cdb}{\Cd{\beta}}
\newcommand{\RLI}[1]{{}_{t_{0}}\!I_{t}^{#1}}
\newcommand{\ML}{E_{\beta}}
\newcommand{\MLtwo}{E_{\beta,\beta}}
\newcommand{\Ew}{\mathcal{E}}
\newcommand{\Ctrl}{\mathcal{C}}
\newcommand{\Rest}{\mathcal{R}}
\newcommand{\Aclass}{\mathcal{A}}
\newcommand{\Rset}{\mathbb{R}}
\newcommand{\dbar}{\bar d}

\newcommand{\ThetaB}{\Theta_{\beta}}

\begin{document}

\begin{frontmatter}

\title{A fixed-memory Halanay inequality for fractional pantograph systems
under aperiodically intermittent control}

\author{Yin Junqi}\ead{e1349164@u.nus.edu}
\address{National University of Singapore}

\begin{abstract}
We establish a Halanay inequality for fractional pantograph systems under aperiodically intermittent control, with the lower terminal of the Caputo derivative fixed at the initial time. The main difficulty arises from the interaction between persistent fractional memory, unbounded proportional delays, and possible growth during rest intervals. Conventional estimates based on the full Mittag-Leffler kernel mass fail to yield a positive stability margin in this setting. By combining complete monotonicity with a rearrangement argument, we derive a strict upper bound on the cumulative contribution of rest intervals under a sliding-window average control rate condition. Together with estimates for the dilation ratio of the Mittag-Leffler function, the resulting comparison principle provides explicit decay rates and ultimate bounds for both weighted and unweighted pantograph delays. We further derive stabilization and ultimate boundedness criteria for multi-link coupled networks using Kirchhoff's matrix-tree theorem. Numerical experiments on coupled fractional pantograph oscillators illustrate the improvement in the certified stability margin from $-1.66$ to $0.922$ and demonstrate how resetting the fractional memory at switching instants can substantially overestimate the rate of decay.
\end{abstract}


\end{frontmatter}

\section{Introduction}\label{sec:intro}

Caputo fractional differential systems capture hereditary and power-law memory effects across viscoelastic, neural, and coupled oscillator dynamics \cite{li2020ade,bao2021tnnls,chen2022neucom,aibinu2025}, where nodes in multi-link networks often interact simultaneously across distinct physical or logical channels \cite{wu2020amc,guo2020jfi,yang2023jfi,zhou2025tsmc}. A fundamental analytical challenge arises when nonlocal fractional memory coexists with pantograph (proportional) delay $z(\theta t)$ ($0<\theta<1$) under aperiodically intermittent control. When the physical hereditary mechanism requires the lower terminal of the Caputo derivative $\Cdb$ to remain fixed at the initial time $t_0$ across all control and rest intervals, for any switching instant $\tau>t_0$ and trajectory $x\in\Aclass$, the fixed-terminal derivative $\Cdb x(t)$ and the switching-reset derivative ${}^C_\tau D_t^\beta x(t)$ differ by the pre-switching memory integral
\[
\Cdb x(t)-{}^C_\tau D_t^\beta x(t)
=\frac{1}{\Gamma(1-\beta)}\int_{t_0}^\tau(t-s)^{-\beta}x'(s)\,ds,
\quad t>\tau>t_0,
\]
as highlighted in recent studies on fractional intermittent control \cite{hu2025asjc,hu2025mmas}. Resetting the lower terminal at a switching instant changes the memory operator. The fixed-terminal formulation therefore requires an estimate that retains the pre-switching history, so intervalwise comparison lemmas based on terminal resets \cite{xu2021tnnls,wei2024tcyb,xu2021matcom,cai2021chaos} do not apply. Instead, one is led to a central question: \emph{when the Caputo lower terminal is fixed at $t_0$, open-loop rest intervals allow a nonnegative growth rate $\bar\lambda\ge0$, and the pantograph lag $t-\theta t=(1-\theta)t$ expands without bound, how can one simultaneously control the contributions of all past rest intervals within a single Volterra integral?}

To see why a sharper kernel estimate is essential, consider a nonnegative functional $v(t)$ satisfying $\Cdb v(t)\le-\ell v(t)+\eta\Ew(t)^{-1}\sup_{\theta t\le s\le t}v(s)$ on the union of control intervals $\Ctrl$ and $\Cdb v(t)\le\bar\lambda v(t)+\eta\Ew(t)^{-1}\sup_{\theta t\le s\le t}v(s)$ on the union of rest intervals $\Rest$. Rewriting the drift globally as $-\ell v(t)+(\ell+\bar\lambda){\bf1}_{\Rest}(t)v(t)$ and applying the fixed-terminal Volterra comparison yields an integral over $\Rest\cap[t_0,t]$ weighted by the weakly singular kernel $(t-s)^{\beta-1}\MLtwo\left(-\ell(t-s)^\beta\right)$. If one bounds this rest-set integral using the full kernel mass $\int_0^{t-t_0}u^{\beta-1}\MLtwo(-\ell u^\beta)\,du\le 1/\ell$, the resulting stability margin collapses to
\[
\ell-\eta-(\ell+\bar\lambda)\cdot 1=-\eta-\bar\lambda\le0,
\]
which can never certify stability for any control gain. Overcoming this obstruction requires a strict rest-kernel contraction factor $\ThetaB(\ell)<1$ that captures the proportion of active control across arbitrary historical scales while remaining compatible with the algebraically decaying Mittag--Leffler envelope over the expanding pantograph horizon $[\theta t,t]$.

The framework developed in this paper addresses this bottleneck and differs fundamentally from two closely related lines of research:
\begin{enumerate}[label=\arabic*.]
\item \emph{Continuous-dissipation fractional and nonlocal Halanay inequalities.} Generalized Halanay and Volterra inequalities have been extensively developed for delayed fractional systems \cite{he2018iet,he2018nd,xu2023cnsns,xu2023fss,du2024ins,du2025matcom,bao2025chaos,wangdu2025cnsns}. In particular, Thinh and Tuan \cite{thinhtuan2025sicon} recently used the subsemigroup property of Mittag--Leffler functions to establish a generalized fractional Halanay inequality and decay estimates, and Ke and Thang \cite{kethang2024jdde} obtained optimal nonlocal Halanay inequalities and decay rates for functional differential equations with unbounded delays. Those results rely on persistent instantaneous dissipation ($-\lambda v(t)$ with $\lambda>0$ for all $t\ge t_0$). Under aperiodically intermittent control, however, the instantaneous drift coefficient switches to $\bar\lambda\ge0$ on recurring rest intervals. Under a sliding-window average control rate condition $|\Ctrl\cap[s,t)|\ge\nu(t-s)-L_0$, we use the complete monotonicity of $\ML$ and a layer-cake rearrangement to establish the explicit rest-kernel bound
\[
\int_{\Rest\cap[t_0,t]}(t-s)^{\beta-1}\MLtwo\left(-\ell(t-s)^\beta\right)ds
\le\frac{\ThetaB(\ell)}{\ell},
\quad
\ThetaB(\ell)=1-\nu\ML\!\left(-\ell\left(\frac{L_0}{\nu}\right)^\beta\right)\in(1-\nu,1),
\]
which accommodates $\bar\lambda\ge0$ without requiring a positive lower bound on individual control widths or a finite upper bound on switching periods.
\item \emph{Integer-order intermittent control of pantograph networks.} For integer-order pantograph systems under continuous or aperiodically intermittent control \cite{ockendon1971,guo2016jfi,ren2023ijc,zhang2025ajc,zhang2026jfi} (including the recent multi-link stochastic pantograph stabilization results of Zhang et al.\ \cite{zhang2026jfi}), exponential comparison envelopes $e^{-\Upsilon t}$ enjoy multiplicative semigroup splitting across switching intervals, but suffer from an unbounded pantograph dilation ratio $e^{-\Upsilon\theta t}/e^{-\Upsilon t}=e^{\Upsilon(1-\theta)t}\to\infty$, necessitating an exponential delay weight $e^{-\varsigma(1-\theta)t}$. In the fixed-terminal Caputo setting, switching intervals cannot be factored multiplicatively, and the natural decay mode is algebraic rather than exponential. For weighted pantograph delays, we pair the Mittag--Leffler weight $\Ew(t)=\ML\left(\sigma(1-\theta)^\beta t^\beta\right)$ with a Pollard-measure submultiplicative inequality to absorb the pantograph lag; furthermore, because $\ML(-y)$ decays as $O(y^{-1})$, the dilation ratio $\kappa_\beta(\theta)=\sup_{y\ge0}\ML(-\theta^\beta y)/\ML(-y)$ is globally finite on $[0,\infty)$, allowing our fixed-memory Halanay inequality to also certify global Mittag--Leffler stability for \emph{unweighted} constant-coefficient pantograph systems ($\sigma=0$, $\Ew(t)\equiv1$).
\end{enumerate}

The main contributions of this paper are summarized as follows:
\begin{enumerate}[label=(\roman*)]
\item We establish a fixed-memory fractional pantograph Halanay theorem (Theorem~\ref{lem:halanay}) and its unweighted counterpart (Corollary~\ref{cor:unweighted}) with fixed lower terminal $t_0$ across all switching intervals. By combining the rest-kernel bound $\ThetaB(\ell)/\ell$ with Pollard-measure composition estimates and a certified global upper bound on the dilation constant $\kappa_\beta(\theta)$, the results accommodate nonnegative rest-interval growth rates for both $\Ew(t)^{-1}$-weighted ($\sigma>0$) and unweighted ($\sigma=0$) pantograph delays and yield explicit decay-rate and ultimate-bound formulas.
\item Combining Theorem~\ref{lem:halanay} with Kirchhoff's matrix-tree identity \cite{lishuai2010}, we derive a Lyapunov-type theorem (Theorem~\ref{thm:lyap}) and a verifiable coefficient-type theorem (Theorem~\ref{thm:coeff}) for multi-link networks requiring strong connectivity only for the aggregate coupling graph, together with an equal-weight reduction (Remark~\ref{rem:graph-comparison}) for digraphs that are not strongly connected.
\item We apply the theoretical criteria to coupled fractional pantograph oscillators (Theorem~\ref{thm:osc}) with heterogeneous channel interactions and possibly negative damping. Numerical experiments verify the stabilization of a negative-damping oscillator network with a growing open-loop trajectory, illustrate the schedule feasibility boundary and high-gain margin behavior, demonstrate ultimate-bound tightening via Young-parameter optimization, and compare the fixed-memory trajectory against a switching-reset implementation.
\end{enumerate}

The remainder of this paper is organized as follows. In Section~\ref{sec:prelim}, we introduce the fractional calculus preliminaries, Mittag--Leffler kernel lemmas, the multi-link pantograph network model, and graph-theoretic tools. In Section~\ref{sec:main}, the rest-kernel estimate, the fixed-memory fractional pantograph Halanay theorem, and the Lyapunov-type and coefficient-type stabilization criteria are derived. In Section~\ref{sec:app}, the theoretical results are applied to coupled fractional pantograph oscillators. In Section~\ref{sec:numerical}, numerical simulations are presented to verify the theoretical analysis. Finally, conclusions are drawn in Section~\ref{sec:conclusion}.

\section{Preliminaries and model}\label{sec:prelim}

Throughout this paper, $|\cdot|$ denotes the Euclidean norm on $\Rset^d$, and for a stacked network state $z=(z_1^\top,\dots,z_N^\top)^\top\in(\Rset^d)^N$, we set $|z|=\left(\sum_{l=1}^N|z_l|^2\right)^{1/2}$. Let $t_{0}>0$, $0<\beta<1$, $0<\theta<1$, $p\ge2$, and $\sigma\ge0$. For $\alpha>0$ and a locally integrable function $h:[t_0,\infty)\to\Rset$, the Riemann--Liouville fractional integral with fixed lower terminal $t_0$ is
\begin{equation}
\RLI{\alpha}h(t)
=\frac{1}{\Gamma(\alpha)}
\int_{t_0}^{t}(t-s)^{\alpha-1}h(s)\,ds .
\label{eq:RLintegral}
\end{equation}
For a locally absolutely continuous function $f:[t_0,\infty)\to\Rset$, the Caputo fractional derivative of order $\beta$ with fixed lower terminal $t_0$ is
\[
\Cdb f(t)=\frac{1}{\Gamma(1-\beta)}
\int_{t_{0}}^{t}(t-s)^{-\beta}f'(s)\,ds
=\RLI{1-\beta}f'(t).
\]
To accommodate the weak derivative singularity at $t_0$ and the piecewise smooth nature of intermittently controlled trajectories, we work in the regularity class
\[
\Aclass=\left\{f\in C([t_0,\infty))\cap AC_{\rm loc}([t_0,\infty)): f\text{ is left locally Lipschitz at every }
t>t_{0}\right\}.
\]
For every $f\in\Aclass$, by the semigroup property $\RLI{\beta}\RLI{1-\beta}f'=\RLI{1}f'$, one has
\begin{equation}
\RLI{\beta}\Cdb f(t)=f(t)-f(t_0),\quad t\ge t_0.
\label{eq:ICidentity}
\end{equation}

The one- and two-parameter Mittag--Leffler functions are defined as
\[
\begin{split}
\ML(x)&=\sum_{n=0}^{\infty}\frac{x^{n}}{\Gamma(\beta n+1)},\\
\MLtwo(x)&=\sum_{n=0}^{\infty}\frac{x^{n}}{\Gamma(\beta n+\beta)},\quad x\in\Rset.
\end{split}
\]
In this paper, we introduce the delay weight
\[
\Ew(t)=\ML\left(\sigma(1-\theta)^{\beta}t^{\beta}\right)\ge1,\quad t\ge t_0,
\]
where $\Ew(t)^{-1}$ acts as a fading gain for the pantograph state $z_l(\theta t)$ when $\sigma>0$ \cite{guo2016jfi,zhang2026jfi} and reduces to the unweighted pantograph case $\Ew(t)\equiv1$ when $\sigma=0$.

\begin{lemma}
\label{lem:kernel-properties}
For every $\lambda>0$, the function $u\mapsto \ML(-\lambda u^{\beta})$ is positive and completely monotone on $(0,\infty)$, and one has
\begin{equation}
\frac{d}{du}\ML(-\lambda u^{\beta})\le0,\quad
\frac{d^{2}}{du^{2}}\ML(-\lambda u^{\beta})\ge0,
\quad u>0.
\label{eq:esecond}
\end{equation}
Moreover, we have
\begin{equation}
\begin{aligned}
\frac{d}{du}\ML(-\lambda u^{\beta})
&=-\lambda u^{\beta-1}\MLtwo(-\lambda u^{\beta}),\\
u^{\beta-1}\MLtwo(-\lambda u^{\beta})&\ge0,\quad
\frac{d}{du}\left[u^{\beta-1}\MLtwo(-\lambda u^{\beta})\right]\le0,
\end{aligned}
\label{eq:kerneldifferential}
\end{equation}
and for every $T>0$,
\begin{equation}
\int_{0}^{T}u^{\beta-1}\MLtwo(-\lambda u^{\beta})\,du
=\frac{1-\ML(-\lambda T^{\beta})}{\lambda}\le\frac1\lambda.
\label{eq:kernelmass}
\end{equation}
\end{lemma}

\begin{proof}
See \cite{pollard1948,kilbas2006,diethelm2010}.
\end{proof}

\begin{lemma}
\label{lem:ML-composition}
For every $y\ge0$,
\begin{equation}
\ML(y)\ML(-y)\ge1.
\label{eq:reciprocal}
\end{equation}
For $a\ge b\ge0$ and $c\ge0$,
\begin{equation}
\ML\left(-c(a-b)^{\beta}\right)
\le \ML(-ca^{\beta})\ML(cb^{\beta}).
\label{eq:composition}
\end{equation}
\end{lemma}

\begin{proof}
By Pollard's representation \cite{pollard1948}, there is a probability measure $\mu_\beta$ on $[0,\infty)$ with moments $\int_0^\infty r^n\,\mu_\beta(dr)=n!/\Gamma(\beta n+1)$ such that
\[
\ML(-y)=\int_0^\infty e^{-yr}\,\mu_\beta(dr).
\]
By monotone convergence, one has
\[
\ML(y)=\int_0^\infty e^{yr}\,\mu_\beta(dr).
\]
Then, by the Cauchy--Schwarz inequality, we obtain \eqref{eq:reciprocal}.

For \eqref{eq:composition}, the case $c=0$ is immediate. For $c>0$ and $u,v\ge0$, note that $r\mapsto e^{-cu^\beta r}$ and $r\mapsto e^{-cv^\beta r}$ are non-increasing on $[0,\infty)$ and $(u+v)^\beta\le u^\beta+v^\beta$. By Chebyshev's integral inequality,
\[
\begin{aligned}
\ML(-cu^\beta)\ML(-cv^\beta)
&\le \int_0^\infty e^{-c(u^\beta+v^\beta)r}\,\mu_\beta(dr)\\
&\le \int_0^\infty e^{-c(u+v)^\beta r}\,\mu_\beta(dr)
=\ML\left(-c(u+v)^\beta\right).
\end{aligned}
\]
Take $u=a-b$ and $v=b$. Then we get
\[
\ML\left(-c(a-b)^\beta\right)\le\frac{\ML(-ca^\beta)}{\ML(-cb^\beta)}.
\]
From \eqref{eq:reciprocal} with $y=cb^\beta$, we obtain \eqref{eq:composition}.
\end{proof}

\begin{lemma}
\label{lem:volterra-comparison}
Let $v\in\Aclass$, $g\in L^\infty_{\mathrm{loc}}([t_0,\infty))$, and $\lambda>0$. If
\[
\Cdb v(t)\le-\lambda v(t)+g(t)\quad \text{for a.e. } t>t_0,
\]
then for all $t\ge t_0$,
\begin{equation}
v(t)\le v(t_0)\ML\left(-\lambda(t-t_0)^{\beta}\right)
+\int_{t_0}^t (t-s)^{\beta-1}\MLtwo\left(-\lambda(t-s)^{\beta}\right)g(s)\,ds.
\label{eq:volterra-comparison}
\end{equation}
\end{lemma}

\begin{proof}
Let $r(t)=g(t)-\Cdb v(t)-\lambda v(t)\ge0$ for a.e.\ $t>t_0$. Since $v\in\Aclass$ satisfies \eqref{eq:ICidentity}, by \cite[Lemma~2]{he2018iet}, one has
\[
v(t)=v(t_0)\ML\left(-\lambda(t-t_0)^{\beta}\right)
+\int_{t_0}^t (t-s)^{\beta-1}\MLtwo\left(-\lambda(t-s)^{\beta}\right)\left[g(s)-r(s)\right]ds.
\]
Since $(t-s)^{\beta-1}\MLtwo\left(-\lambda(t-s)^\beta\right)\ge0$ by Lemma~\ref{lem:kernel-properties} and $r(s)\ge0$, \eqref{eq:volterra-comparison} follows.
\end{proof}

\begin{lemma}
\label{lem:mixed-convolution}
Let $0<\Upsilon<\lambda$. Then, for every $T\ge0$,
\begin{equation}
\int_0^T (T-s)^{\beta-1}\MLtwo\left(-\lambda(T-s)^{\beta}\right)
\ML(-\Upsilon s^{\beta})\,ds
=\frac{\ML(-\Upsilon T^{\beta})-\ML(-\lambda T^{\beta})}
{\lambda-\Upsilon}.
\label{eq:mixed-convolution}
\end{equation}
\end{lemma}

\begin{proof}
From \cite{kilbas2006,diethelm2010}, for $a>0$, the Laplace transforms of the Mittag--Leffler functions are
\[
\mathcal L\{\ML(-a t^\beta)\}(z)=\frac{z^{\beta-1}}{z^\beta+a},
\quad
\mathcal L\{t^{\beta-1}\MLtwo(-a t^\beta)\}(z)=\frac{1}{z^\beta+a}.
\]
By the convolution theorem, one has
\begin{align*}
\mathcal L\left\{\left[t^{\beta-1}\MLtwo(-\lambda t^\beta)\right]
*\left[\ML(-\Upsilon t^\beta)\right]\right\}(z)
&=\frac{z^{\beta-1}}{(z^\beta+\lambda)(z^\beta+\Upsilon)}\\
&=\frac{1}{\lambda-\Upsilon}
\left(\frac{z^{\beta-1}}{z^\beta+\Upsilon}-\frac{z^{\beta-1}}{z^\beta+\lambda}\right).
\end{align*}
Taking the inverse Laplace transform, we obtain \eqref{eq:mixed-convolution}.
\end{proof}

\paragraph{The Model}
Consider a multi-link network of $N$ coupled nodes in $\Rset^{d}$, with state $z_l(t)\in\Rset^d$ and pantograph-delayed state $\bar z_l(t):=z_l(\theta t)$ at node $l\in\{1,\dots,N\}$. Denote the intrinsic drift of node $l$ by $f_l(t,z_l,\bar z_l)$, the $q$th-channel coupling weight from node $h$ to node $l$ by $b_{lh}^{(q)}\ge0$ ($q=1,\dots,M$), and the corresponding channel interaction map by $T_{lh}^{(q)}(z_l,z_h)$. The network dynamics are governed for a.e.\ $t>t_0$ by
\begin{equation}
\begin{split}
\Cdb z_l(t)
={}&f_l\left(t,z_l(t),z_l(\theta t)\right)
+\sum_{q=1}^{M}\sum_{h=1}^{N}b_{lh}^{(q)}
T_{lh}^{(q)}\left(z_l(t),z_h(t)\right)\\
&+u_l\left(t,z_l(t)\right)+d_l(t),\quad l=1,\ldots,N,
\end{split}
\label{eq:system}
\end{equation}
where $b_{ll}^{(q)}=0$ (any self-interaction is absorbed into $f_l$) and $d_l(t)\in\Rset^d$ is an external disturbance. The initial history on $[\theta t_{0},t_{0}]$ is given by $z(s)=\zeta(s)\in C([\theta t_0,t_0];(\Rset^d)^N)$ with supremum norm $\|\zeta\|=\sup_{\theta t_{0}\le s\le t_{0}}|\zeta(s)|$.

The aperiodically intermittent feedback controller is defined by
\begin{equation}
u_l(t,z_l)=
\begin{cases}
-\pi_l z_l(t),&t\in[t_m,s_m),\\
0,&t\in[s_m,t_{m+1}),
\end{cases}
\label{eq:control}
\end{equation}
where $\pi_l>0$ is the control gain and the switching instants satisfy $t_0<s_0<t_1<s_1<\cdots$ with $\lim_{m\to\infty}t_m=\infty$. We denote the union of control intervals and rest intervals by
\[
\Ctrl=\bigcup_{m\ge0}[t_m,s_m),\quad
\Rest=\bigcup_{m\ge0}[s_m,t_{m+1}),
\]
respectively. For fixed parameters $\nu\in(0,1)$ and $L_0>0$, the control schedule is assumed to satisfy the sliding-window average control rate condition
\begin{equation}
|\Ctrl\cap[s,t)|\ge\nu(t-s)-L_0,\quad t_0\le s<t,
\label{eq:acr}
\end{equation}
where $|\cdot|$ on time subsets denotes Lebesgue measure. Taking $[s,t)=[s_m,t_{m+1})$ in \eqref{eq:acr}, we obtain
\begin{equation}
t_{m+1}-s_m\le \frac{L_0}{\nu}.
\label{eq:restwidth}
\end{equation}
\begin{remark}\label{rem:schedule-role}
Condition \eqref{eq:acr} is equivalent to the sliding-window rest bound $|\Rest\cap[s,t)|\le (1-\nu)(t-s)+L_0$ for all $t_0\le s<t$. While \eqref{eq:restwidth} prevents arbitrarily long open-loop intervals, \eqref{eq:acr} requires neither a positive lower bound on the individual control widths $s_m-t_m$ nor a finite upper bound on the cycle lengths $t_{m+1}-t_m$.
\end{remark}

We assume throughout that system \eqref{eq:system} admits a unique global solution on $[\theta t_0,\infty)$ for every continuous initial history $\zeta$, that each state component belongs to $\Aclass$ on $[t_0,\infty)$, and that
\begin{equation}
f_l(t,0,0)=T_{lh}^{(q)}(0,0)=0,\quad
\sup_{t\ge t_0,\,1\le l\le N}|d_l(t)|\le\dbar .
\label{eq:standing}
\end{equation}

\begin{definition}
\label{def:mlub}
System \eqref{eq:system} is said to be uniformly $p$th-order Mittag--Leffler ultimately bounded if there exist constants $C,\Upsilon>0$ and $C_0,K\ge0$, independent of $t$ and the initial history $\zeta$, such that
\begin{equation}
|z(t)|^{p}\le \left(C\|\zeta\|^{p}+C_0\right)
\ML\left(-\Upsilon(t-t_0)^{\beta}\right)+K,\quad t\ge t_0.
\label{eq:stability}
\end{equation}
Here $K$ is an asymptotic ultimate bound satisfying $\limsup_{t\to\infty}|z(t)|^p\le K$, and $\left(C_0+K\right)$ bounds the disturbance contribution uniformly for all $t\ge t_0$. When $\dbar=0$ and $C_0=K=0$, system \eqref{eq:system} is said to be uniformly $p$th-order Mittag--Leffler stable.
\end{definition}

For a weighted directed graph $\mathcal G$ on $N$ vertices, we write $a_{lh}>0$ if and only if there is a directed edge from vertex $h$ to vertex $l$, with $a_{ll}=0$. The Laplacian matrix $L=(\ell_{lh})_{N\times N}$ of $(\mathcal G,(a_{lh}))$ is defined by
\[
\ell_{lh}=-a_{lh}\quad (l\ne h),
\quad
\ell_{ll}=\sum_{r\ne l}a_{lr}.
\]
Let $c_l$ denote the cofactor of the $l$th diagonal entry of $L$. By the directed matrix-tree theorem \cite{lishuai2010}, if $\mathcal G$ is strongly connected, then $c_l>0$ for all $l=1,\ldots,N$. Moreover, let $\mathfrak U(\mathcal G)$ denote the set of all spanning unicyclic subgraphs of $\mathcal G$. Each $Q\in\mathfrak U(\mathcal G)$ contains a unique directed cycle $\mathcal C_Q$ and has positive weight $W(Q):=\prod_{(h,l)\in\mathcal E(Q)}a_{lh}>0$. For any family of real quantities $R_{lh}$, Kirchhoff's identity \cite{lishuai2010} states that
\begin{equation}
\sum_{l=1}^{N}\sum_{h=1}^{N}c_l a_{lh}R_{lh}
=
\sum_{Q\in\mathfrak U(\mathcal G)}
W(Q)
\sum_{(h,l)\in\mathcal E(\mathcal C_Q)}R_{lh}.
\label{eq:kirchhoff}
\end{equation}
Consequently, if $\sum_{(h,l)\in\mathcal E(C)}R_{lh}\le0$ along every directed cycle $C$ of $\mathcal G$, then $\sum_{l=1}^{N}\sum_{h=1}^{N}c_l a_{lh}R_{lh}\le0$.

\section{Main results}\label{sec:main}

In this section, we first estimate the Mittag--Leffler kernel integral on the rest set $\Rest$ and establish the pantograph delay inequality for our comparison function.

\begin{lemma}
\label{lem:kernel}
Let $\lambda>0$ and define
\begin{equation}
\ThetaB=1-\nu\ML\left(-\lambda\left(\frac{L_0}{\nu}\right)^{\beta}\right).
\label{eq:theta}
\end{equation}
Under condition \eqref{eq:acr}, one has $1-\nu<\ThetaB<1$ and
\begin{equation}
\int_{\Rest\cap[t_0,t]}(t-s)^{\beta-1}\MLtwo\left(-\lambda(t-s)^{\beta}\right)ds
\le\frac{\ThetaB}{\lambda},\quad t>t_0.
\label{eq:restkernel}
\end{equation}
Furthermore, for $\sigma>0$, $A,\delta\ge0$, and $0<\Upsilon\le\sigma$, let
\[
\mathcal W(t)=
\begin{cases}
A+\delta,&\theta t_0\le t\le t_0,\\
A \ML\left(-\Upsilon(t-t_0)^{\beta}\right)+\delta,&t>t_0.
\end{cases}
\]
Then $\mathcal W$ is non-increasing and for all $t\ge t_0$, one has
\begin{equation}
\frac{\mathcal W(\theta t)}{\Ew(t)}
\le A \ML\left(-\Upsilon(t-t_0)^{\beta}\right)+\frac{\delta}{\Ew(t)}
\le\mathcal W(t).
\label{eq:absorb}
\end{equation}
\end{lemma}

\begin{proof}
For $t>t_0$, let $\Rest_t=\{t-s:s\in\Rest\cap[t_0,t]\}\subset[0,t-t_0]$. From \eqref{eq:acr}, for every $u\ge0$, we have
\[
|\Rest_t\cap[0,u]|
\le G(u):=\min\{u,(1-\nu)u+L_0\}
=\int_0^u g(s)\,ds,
\]
where $g(s)=1$ on $[0,L_0/\nu)$ and $g(s)=1-\nu$ on $[L_0/\nu,\infty)$. By Lemma~\ref{lem:kernel-properties}, $u^{\beta-1}\MLtwo(-\lambda u^\beta)\ge0$ is non-increasing on $(0,\infty)$, so each superlevel set $\{u>0:u^{\beta-1}\MLtwo(-\lambda u^\beta)>y\}$ differs by at most an endpoint from an interval $(0,u_y)$. By the layer-cake formula and Fubini's theorem, one obtains
\begin{align*}
\int_{\Rest_t}u^{\beta-1}\MLtwo(-\lambda u^{\beta})\,du
&=\int_0^\infty |\Rest_t\cap(0,u_y)|\,dy
\le \int_0^\infty G(u_y)\,dy\\
&=\int_0^\infty g(u)\left(\int_0^{u^{\beta-1}\MLtwo(-\lambda u^{\beta})}dy\right)du\\
&=\int_0^\infty g(u)u^{\beta-1}\MLtwo(-\lambda u^{\beta})\,du.
\end{align*}
From \eqref{eq:kernelmass}, we obtain
\[
\int_{\Rest_t}u^{\beta-1}\MLtwo(-\lambda u^{\beta})\,du
\le\frac{1-\ML\left(-\lambda(L_0/\nu)^{\beta}\right)}{\lambda}
+(1-\nu)\frac{\ML\left(-\lambda(L_0/\nu)^{\beta}\right)}{\lambda}
=\frac{\ThetaB}{\lambda}.
\]
Since $0<\ML\left(-\lambda(L_0/\nu)^\beta\right)<1$, we have $1-\nu<\ThetaB<1$.

Next, we prove \eqref{eq:absorb}. When $\theta t\ge t_0$, we have $\mathcal W(\theta t)=A\ML\left(-\Upsilon(\theta t-t_0)^\beta\right)+\delta$. From \eqref{eq:composition} with $a=t-t_0$, $b=(1-\theta)t$, and $c=\Upsilon\le\sigma$, one has
\[
\ML\left(-\Upsilon(\theta t-t_0)^{\beta}\right)
\le \ML\left(-\Upsilon(t-t_0)^{\beta}\right)\ML\left(\Upsilon(1-\theta)^\beta t^\beta\right)
\le \ML\left(-\Upsilon(t-t_0)^{\beta}\right)\Ew(t).
\]
When $\theta t<t_0$, we have $\mathcal W(\theta t)=A+\delta$ and $t-t_0<(1-\theta)t$, so $\ML\left(\Upsilon(t-t_0)^\beta\right)\le\Ew(t)$. By \eqref{eq:reciprocal}, $1/\Ew(t)\le 1/\ML\left(\Upsilon(t-t_0)^\beta\right)\le\ML\left(-\Upsilon(t-t_0)^\beta\right)$. Since $\Ew(t)\ge1$, \eqref{eq:absorb} holds in both cases.
\end{proof}

Combining Lemmas~\ref{lem:volterra-comparison} and \ref{lem:kernel}, we now establish the fixed-memory fractional pantograph Halanay theorem.

\begin{theorem}
\label{lem:halanay}
Let $v:[\theta t_0,\infty)\to\Rset_+$ be continuous with $v|_{[t_0,\infty)}\in\Aclass$, and suppose that for a.e.\ $t>t_0$,
\begin{align}
\Cdb v(t)&\le-\lambda v(t)
+\frac{\eta}{\Ew(t)}
\sup_{\theta t\le s\le t}v(s)+\varepsilon,
&&t\in\Ctrl,\label{eq:Hc}\\
\Cdb v(t)&\le\bar\lambda v(t)
+\frac{\eta}{\Ew(t)}
\sup_{\theta t\le s\le t}v(s)+\varepsilon,
&&t\in\Rest,\label{eq:Hr}
\end{align}
where $\lambda>0$, $\sigma>0$, $\eta,\bar\lambda,\varepsilon\ge0$, and \eqref{eq:acr} holds. If
\begin{equation}
\varpi:=\lambda-\eta-(\lambda+\bar\lambda)\ThetaB>0,
\label{eq:margin}
\end{equation}
let
\begin{equation}
\Upsilon_*:=
\min\left\{\sigma(1-\theta)^\beta,\,
\frac{\lambda\varpi}
{\lambda+(\lambda+\bar\lambda)(1-\ThetaB)}\right\}.
\label{eq:upsilon-star}
\end{equation}
Then, for every $\Upsilon\in(0,\Upsilon_*)$, there exist constants $C_1, C_2>0$ such that for all $t\ge t_0$,
\begin{equation}
v(t)\le
\left(C_1J+C_2\varepsilon\right)
\ML\left(-\Upsilon(t-t_0)^\beta\right)+
\frac{\varepsilon}{\varpi+\eta},
\quad
J=\sup_{\theta t_0\le s\le t_0}v(s).
\label{eq:halanay}
\end{equation}
In particular, $\limsup_{t\to\infty}v(t)\le\varepsilon/(\varpi+\eta)$.
\end{theorem}

\begin{proof}
From \eqref{eq:Hc} and \eqref{eq:Hr}, for a.e.\ $t>t_0$, one has
\[
\Cdb v(t)\le-\lambda v(t)
+(\lambda+\bar\lambda){\bf1}_{\Rest}(t)v(t)
+\frac{\eta}{\Ew(t)}\sup_{\theta t\le s\le t}v(s)+\varepsilon .
\]
By Lemma~\ref{lem:volterra-comparison} and \eqref{eq:kernelmass}, for every $t\ge t_0$, we have
\begin{equation}
\label{eq:volterra}
\begin{split}
v(t)\le{}&v(t_0)\ML\left(-\lambda(t-t_0)^{\beta}\right)\\
&+(\lambda+\bar\lambda)
\int_{\Rest\cap[t_0,t]}(t-s)^{\beta-1}\MLtwo\left(-\lambda(t-s)^{\beta}\right)v(s)\,ds\\
&+\eta\int_{t_0}^t (t-s)^{\beta-1}\MLtwo\left(-\lambda(t-s)^{\beta}\right)
\frac{\sup_{\theta s\le\xi\le s}v(\xi)}{\Ew(s)}\,ds\\
&+\frac{\varepsilon}{\lambda}
\left[1-\ML\left(-\lambda(t-t_0)^{\beta}\right)\right].
\end{split}
\end{equation}

For any fixed $\Upsilon\in(0,\Upsilon_*)$, it follows directly from \eqref{eq:upsilon-star} that $\Upsilon<\min\{\varpi,\sigma,\lambda\}$ and
\begin{align}
\gamma
&:=1-\frac{(\lambda+\bar\lambda)\ThetaB}{\lambda}
-\frac{\eta}{\lambda-\Upsilon}
-\frac{(\lambda+\bar\lambda)\Upsilon}
{\lambda(\lambda-\Upsilon)}\notag\\
&=\frac{\lambda\varpi-
\Upsilon\left[\lambda+(\lambda+\bar\lambda)(1-\ThetaB)\right]}
{\lambda(\lambda-\Upsilon)}>0.
\label{eq:gamma-margin}
\end{align}
Let
\begin{equation}
K=\frac{\varepsilon}{\varpi+\eta}
=\frac{\varepsilon}{\lambda-(\lambda+\bar\lambda)\ThetaB},\quad
C_1=1+\frac{2}{\gamma},\quad
C_2=\frac{2}{\gamma(\varpi+\eta)}
\left(1+\frac{\eta}{\lambda-\Upsilon}\right),
\label{eq:A-C1-C2}
\end{equation}
and set $A=C_1J+C_2\varepsilon$. For any $\kappa>0$, let $A_\kappa=A+\kappa>0$ and define
\[
\mathcal W_\kappa(t)=
\begin{cases}
A_\kappa+K,&\theta t_0\le t\le t_0,\\
A_\kappa \ML\left(-\Upsilon(t-t_0)^{\beta}\right)+K,&t>t_0.
\end{cases}
\]

Since $C_1>1$ and $\kappa>0$, we have $v(s)\le J<A_\kappa+K=\mathcal W_\kappa(s)$ for all $s\in[\theta t_0,t_0]$. We claim that
\begin{equation}
v(t)\le\mathcal W_\kappa(t),\quad t\ge t_0.
\label{eq:claim-Wkappa}
\end{equation}
Suppose, on the contrary, that \eqref{eq:claim-Wkappa} is false. Then there exists a first contact time $t^*>t_0$ such that $v(t^*)=\mathcal W_\kappa(t^*)$ and $v(s)<\mathcal W_\kappa(s)$ for all $s\in[\theta t_0,t^*)$. Let $T=t^*-t_0>0$. Since $\mathcal W_\kappa$ is non-increasing, for every $s\in[t_0,t^*]$, we get $\sup_{\theta s\le\xi\le s}v(\xi)\le\mathcal W_\kappa(\theta s)$. By Lemma~\ref{lem:kernel}, one has
\begin{equation}
\frac{\sup_{\theta s\le\xi\le s}v(\xi)}{\Ew(s)}
\le\frac{\mathcal W_\kappa(\theta s)}{\Ew(s)}
\le A_\kappa \ML\left(-\Upsilon(s-t_0)^{\beta}\right)+\frac{K}{\Ew(s)}.
\label{eq:delay-at-contact}
\end{equation}
In view of \eqref{eq:reciprocal} and $\Upsilon<\sigma(1-\theta)^\beta$, for every $s\ge t_0$, we have
\[
\frac1{\Ew(s)}
\le\frac1{\ML\left(\sigma(1-\theta)^\beta(s-t_0)^\beta\right)}
\le \ML\left(-\sigma(1-\theta)^\beta(s-t_0)^\beta\right)
\le \ML\left(-\Upsilon(s-t_0)^{\beta}\right).
\]
Then, from \eqref{eq:delay-at-contact} and Lemma~\ref{lem:mixed-convolution}, we obtain
\begin{align}
&\int_{t_0}^{t^*}(t^*-s)^{\beta-1}\MLtwo\left(-\lambda(t^*-s)^{\beta}\right)
\frac{\sup_{\theta s\le\xi\le s}v(\xi)}{\Ew(s)}\,ds\notag\\
&\quad\le(A_\kappa+K)
\frac{\ML(-\Upsilon T^{\beta})-\ML(-\lambda T^{\beta})}{\lambda-\Upsilon}
\le\frac{A_\kappa+K}{\lambda-\Upsilon}\ML(-\Upsilon T^{\beta}).
\label{eq:delay-convolution-bound}
\end{align}

On the other hand, for $s\in[t_0,t^*]$, we can write
\[
\mathcal W_\kappa(s)
=\left[A_\kappa\ML(-\Upsilon T^\beta)+K\right]
+A_\kappa\left[\ML\left(-\Upsilon(s-t_0)^\beta\right)-\ML(-\Upsilon T^\beta)\right],
\]
where $\ML\left(-\Upsilon(s-t_0)^\beta\right)-\ML(-\Upsilon T^\beta)\ge0$. Applying \eqref{eq:restkernel}, Lemma~\ref{lem:mixed-convolution}, and \eqref{eq:kernelmass} gives
\begin{align}
&\int_{\Rest\cap[t_0,t^*]}(t^*-s)^{\beta-1}\MLtwo\left(-\lambda(t^*-s)^{\beta}\right)v(s)\,ds\notag\\
&\quad\le
\frac{\ThetaB}{\lambda}\left[A_\kappa\ML(-\Upsilon T^{\beta})+K\right]\notag\\
&\quad\quad+A_\kappa\int_0^T (T-\tau)^{\beta-1}\MLtwo\left(-\lambda(T-\tau)^{\beta}\right)
\left[\ML(-\Upsilon\tau^{\beta})-\ML(-\Upsilon T^{\beta})\right]d\tau\notag\\
&\quad=\frac{\ThetaB}{\lambda}\left[A_\kappa\ML(-\Upsilon T^{\beta})+K\right]
+A_\kappa\left[\frac{\ML(-\Upsilon T^{\beta})-\ML(-\lambda T^{\beta})}{\lambda-\Upsilon}
-\frac{\ML(-\Upsilon T^{\beta})\left[1-\ML(-\lambda T^{\beta})\right]}{\lambda}\right]\notag\\
&\quad\le\frac{\ThetaB}{\lambda}\left[A_\kappa\ML(-\Upsilon T^{\beta})+K\right]
+\frac{A_\kappa\Upsilon}{\lambda(\lambda-\Upsilon)}\ML(-\Upsilon T^{\beta}).
\label{eq:rest-convolution-bound}
\end{align}

At $t=t^*$, from \eqref{eq:volterra}, \eqref{eq:delay-convolution-bound}, \eqref{eq:rest-convolution-bound}, and $1-\ML(-\lambda T^\beta)\le1$, we get
\begin{align*}
A_\kappa\ML(-\Upsilon T^{\beta})+K
&\le J \ML(-\lambda T^{\beta})
+\left[\frac{(\lambda+\bar\lambda)\ThetaB}{\lambda}
+\frac{(\lambda+\bar\lambda)\Upsilon}{\lambda(\lambda-\Upsilon)}
+\frac{\eta}{\lambda-\Upsilon}\right]A_\kappa\ML(-\Upsilon T^{\beta})\\
&\quad+\frac{(\lambda+\bar\lambda)\ThetaB}{\lambda}K
+\frac{\eta K}{\lambda-\Upsilon}\ML(-\Upsilon T^{\beta})
+\frac{\varepsilon}{\lambda}.
\end{align*}
By \eqref{eq:gamma-margin} and \eqref{eq:A-C1-C2}, note that $\left[1-(\lambda+\bar\lambda)\ThetaB/\lambda\right]K=\varepsilon/\lambda$. Since $\Upsilon<\lambda$, we have $\ML(-\lambda T^\beta)\le\ML(-\Upsilon T^\beta)$, and therefore one has
\begin{equation}
\gamma A_\kappa \ML(-\Upsilon T^{\beta})
\le J \ML(-\lambda T^{\beta})
+\frac{\eta K}{\lambda-\Upsilon}\ML(-\Upsilon T^{\beta})
\le\left(J+\frac{\eta K}{\lambda-\Upsilon}\right)\ML(-\Upsilon T^{\beta}).
\label{eq:first-contact-necessary}
\end{equation}
From \eqref{eq:first-contact-necessary}, we obtain $\gamma A_\kappa\le J+\eta K/(\lambda-\Upsilon)$. However, by \eqref{eq:A-C1-C2} and $A_\kappa=C_1J+C_2\varepsilon+\kappa$, one has
\[
\gamma A_\kappa-\left(J+\frac{\eta K}{\lambda-\Upsilon}\right)
=(\gamma+1)J+\left(2+\frac{\eta}{\lambda-\Upsilon}\right)K+\gamma\kappa
\ge\gamma\kappa>0,
\]
which is a contradiction. Thus \eqref{eq:claim-Wkappa} holds for all $t\ge t_0$. Letting $\kappa\to0^+$, we obtain \eqref{eq:halanay}. Since $\ML\left(-\Upsilon(t-t_0)^\beta\right)\to0$ as $t\to\infty$, we have $\limsup_{t\to\infty}v(t)\le\varepsilon/(\varpi+\eta)$.
\end{proof}

\begin{corollary}
\label{cor:unweighted}
Suppose $\sigma=0$ (so that $\Ew(t)\equiv1$ in \eqref{eq:Hc}--\eqref{eq:Hr}), and define the Mittag--Leffler dilation constant
\begin{equation}
\kappa_\beta(\theta):=\sup_{y\ge0}\frac{\ML(-\theta^\beta y)}{\ML(-y)}\in\left[\theta^{-\beta},\infty\right).
\label{eq:kappa-beta}
\end{equation}
If
\begin{equation}
\tilde\varpi:=\lambda-\kappa_\beta(\theta)\eta-(\lambda+\bar\lambda)\ThetaB>0,
\label{eq:unweighted-margin}
\end{equation}
then for every $\Upsilon\in(0,\tilde\Upsilon_*)$, where $\tilde\Upsilon_*\in(0,\lambda)$ is the unique root of
\begin{equation}
\tilde\gamma(\Upsilon):=1-\frac{(\lambda+\bar\lambda)\ThetaB}{\lambda}
-\frac{\kappa_\beta(\theta)\eta}
{(\lambda-\Upsilon)\ML\left(-\Upsilon(1-\theta)^\beta t_0^\beta\right)}
-\frac{(\lambda+\bar\lambda)\Upsilon}{\lambda(\lambda-\Upsilon)}=0,
\label{eq:gamma-tilde}
\end{equation}
one has for all $t\ge t_0$,
\begin{equation}
v(t)\le\left(1+\frac{2}{\tilde\gamma(\Upsilon)}\right)J
\ML\left(-\Upsilon(t-t_0)^\beta\right)+\frac{\varepsilon}{\varpi},
\label{eq:halanay-unweighted}
\end{equation}
where $\varpi=\lambda-\eta-(\lambda+\bar\lambda)\ThetaB\ge\tilde\varpi>0$.
\end{corollary}

\begin{proof}
Since $y\mapsto\ML(-\theta^\beta y)/\ML(-y)$ is continuous on $[0,\infty)$, equals $1$ at $y=0$, and tends to $\theta^{-\beta}$ as $y\to\infty$ by $\lim_{y\to\infty}y\ML(-y)=1/\Gamma(1-\beta)>0$ \cite{kilbas2006,diethelm2010}, the supremum $\kappa_\beta(\theta)\in[\theta^{-\beta},\infty)$ is finite. In addition, $\Upsilon\mapsto\tilde\gamma(\Upsilon)$ is continuous and strictly decreasing on $(0,\lambda)$ with $\lim_{\Upsilon\to0^+}\tilde\gamma(\Upsilon)=\tilde\varpi/\lambda>0$ and $\lim_{\Upsilon\to\lambda^-}\tilde\gamma(\Upsilon)=-\infty$, ensuring a unique root $\tilde\Upsilon_*\in(0,\lambda)$.

Fix $\Upsilon\in(0,\tilde\Upsilon_*)$ and set $K=\varepsilon/\varpi$, $C_1=1+2/\tilde\gamma(\Upsilon)$, and $A_\kappa=C_1J+\kappa$ for $\kappa>0$. For every $s\ge t_0$, writing $\theta(s-t_0)=(\theta s-t_0)+(1-\theta)t_0$ and using $\ML(-cu^\beta)\ML(-cv^\beta)\le\ML(-c(u+v)^\beta)$ from the proof of Lemma~\ref{lem:ML-composition} when $\theta s\ge t_0$ (and monotonicity of $\ML$ when $\theta s<t_0$), we obtain
\[
\mathcal W_\kappa(\theta s)
\le\frac{A_\kappa\ML\left(-\Upsilon\theta^\beta(s-t_0)^\beta\right)}
{\ML\left(-\Upsilon(1-\theta)^\beta t_0^\beta\right)}+K
\le\frac{\kappa_\beta(\theta)A_\kappa}
{\ML\left(-\Upsilon(1-\theta)^\beta t_0^\beta\right)}
\ML\left(-\Upsilon(s-t_0)^\beta\right)+K.
\]
At the first contact time $t^*=t_0+T$, substituting this bound into \eqref{eq:volterra} with $\Ew(s)\equiv1$ and invoking Lemma~\ref{lem:mixed-convolution} and \eqref{eq:kernelmass} shows that
\[
\eta\int_{t_0}^{t^*}(t^*-s)^{\beta-1}\MLtwo\left(-\lambda(t^*-s)^\beta\right)
\sup_{\theta s\le\xi\le s}v(\xi)\,ds
\le\frac{\kappa_\beta(\theta)\eta A_\kappa}
{(\lambda-\Upsilon)\ML\left(-\Upsilon(1-\theta)^\beta t_0^\beta\right)}
\ML(-\Upsilon T^\beta)+\frac{\eta K}{\lambda}.
\]
Combined with \eqref{eq:rest-convolution-bound} and $\left[1-\left((\lambda+\bar\lambda)\ThetaB+\eta\right)/\lambda\right]K=\varepsilon/\lambda$, this forces $\tilde\gamma(\Upsilon)A_\kappa\le J$, contradicting $A_\kappa>J/\tilde\gamma(\Upsilon)$. Letting $\kappa\to0^+$ establishes \eqref{eq:halanay-unweighted}.
\end{proof}

\begin{remark}\label{rem:halanay-comparison}
Theorem~\ref{lem:halanay} and Corollary~\ref{cor:unweighted} allow a nonnegative instantaneous growth coefficient $\bar\lambda\ge0$ on the rest intervals while preserving the Caputo memory from the fixed lower terminal $t_0$. In integer-order pantograph systems \cite{ockendon1971,guo2016jfi,zhang2025ajc,zhang2026jfi}, an exponential envelope $e^{-\Upsilon t}$ has an unbounded pantograph ratio $e^{-\Upsilon\theta t}/e^{-\Upsilon t}=e^{\Upsilon(1-\theta)t}\to\infty$, so exponential comparison analyses introduce an exponential fading weight $e^{-\varsigma(1-\theta)t}$ to establish exponential stability. For Caputo fractional systems, by contrast, the algebraic tail $\ML(-y)\sim\left[\Gamma(1-\beta)y\right]^{-1}$ is scale-invariant and yields the finite dilation constant $\kappa_\beta(\theta)$ in \eqref{eq:kappa-beta}. Introducing the weight $\Ew(t)^{-1}$ ($\sigma>0$) in Theorem~\ref{lem:halanay} reduces the delay margin penalty from $\kappa_\beta(\theta)\eta$ to $\eta$ and removes $\eta$ from the asymptotic disturbance denominator $\varpi+\eta$, whereas Corollary~\ref{cor:unweighted} shows that unweighted constant-coefficient pantograph delays ($\sigma=0$, $\Ew(t)\equiv1$) still achieve global Mittag--Leffler stabilization and ultimate boundedness whenever $\tilde\varpi>0$. In Corollary~\ref{cor:unweighted}, when $\eta>0$ and the remaining parameters are fixed, a larger initial time $t_0$ lowers the proof-derived upper bound $\tilde\Upsilon_*$ in \eqref{eq:gamma-tilde}, whereas the stability condition $\tilde\varpi>0$ in \eqref{eq:unweighted-margin} is independent of $t_0$.

The role of $\ThetaB$ can be seen directly from the stability margins \eqref{eq:margin} and \eqref{eq:unweighted-margin}. If one used the uniform full-kernel bound $1/\lambda$ in \eqref{eq:kernelmass} in place of \eqref{eq:restkernel}, then $\ThetaB$ would be replaced by $1$, so that
\[
\lambda-\eta-(\lambda+\bar\lambda)
=-\eta-\bar\lambda\le0,
\]
and neither $\varpi>0$ nor $\tilde\varpi>0$ could be satisfied. The strict bound $\ThetaB<1$ retains the control schedule information needed for a positive margin in the global comparison argument. To characterize the feasible schedules explicitly, let $h:=L_0/\nu$ denote the rest-width upper bound in \eqref{eq:restwidth}, so that the weighted margin takes the form $m(\ell)=\nu(\ell+\bar\lambda)\ML(-\ell h^\beta)-(\eta+\bar\lambda)$. When $\eta+\bar\lambda>0$, the remaining coefficients are fixed, and the feedback gain can be chosen sufficiently large, substituting $x=\ell h^\beta$ yields
\[
\exists\,\ell>0:\ m(\ell)>0
\quad\Longleftrightarrow\quad
h^\beta<\sup_{x>0}
\frac{\nu x\ML(-x)}
     {\eta+\bar\lambda-\nu\bar\lambda\ML(-x)}.
\]
Here $h=L_0/\nu$ is the maximum admissible rest width under the sliding-window condition \eqref{eq:acr}; the corresponding zero contour characterizes the boundary of this sufficient criterion for the given coefficients, whereas actual system instability must be assessed separately.
\end{remark}

We now combine Theorem~\ref{lem:halanay} with Kirchhoff's identity \eqref{eq:kirchhoff} to establish a general Lyapunov-type stabilization theorem for the multi-link network \eqref{eq:system}.

\begin{theorem}
\label{thm:lyap}
Let $\sigma>0$, and assume \eqref{eq:acr} and \eqref{eq:standing}. Suppose there exist continuous functions
\[
W_l:[\theta t_0,\infty)\times\Rset^d\to\Rset_+,
\quad
R_{lh}:[t_0,\infty)\times(\Rset^d)^N\to\Rset,
\]
satisfying the following conditions:
\begin{enumerate}
    \item[\rm (A1)]
    For each $l=1,\dots,N$, the composite map $t\mapsto W_l(t,z_l(t))$ belongs to $\Aclass$ on $[t_0,\infty)$, and there exist positive constants $\xi_l,\varrho_l>0$ such that for all $(t,z_l)\in[\theta t_0,\infty)\times\Rset^d$,
    \[
    \xi_l|z_l|^p
    \le
    W_l(t,z_l)
    \le
    \varrho_l|z_l|^p.
    \]

    \item[\rm (A2)]
    There exist constants $\alpha_l>0$ and $\bar{\alpha}_l,\delta_l,\epsilon_l,a_{lh}\ge0$ with $a_{ll}=0$ such that for a.e.\ $t>t_0$,
    \begin{align}
    \Cdb W_l\left(t,z_l(t)\right)
    &\le
    -\alpha_l W_l\left(t,z_l(t)\right)
    +\frac{\delta_l}{\Ew(t)}W_l\left(\theta t,z_l(\theta t)\right)
    +\sum_{h=1}^N a_{lh}R_{lh}
    +\epsilon_l,
    && t\in\Ctrl,
    \label{eq:thm33_control}
    \\
    \Cdb W_l\left(t,z_l(t)\right)
    &\le
    \bar{\alpha}_l W_l\left(t,z_l(t)\right)
    +\frac{\delta_l}{\Ew(t)}W_l\left(\theta t,z_l(\theta t)\right)
    +\sum_{h=1}^N a_{lh}R_{lh}
    +\epsilon_l,
    && t\in\Rest.
    \label{eq:thm33_rest}
    \end{align}

    \item[\rm (A3)]
    The weighted digraph $(\mathcal G,(a_{lh}))$ is strongly connected, and $\sum_{(h,l)\in\mathcal E(C)}R_{lh}\le0$ along every directed cycle $C$ of $\mathcal G$.
\end{enumerate}

Let
\[
\lambda_0:=\min_{1\le l\le N}\alpha_l,
\quad
\bar{\lambda}:=\max_{1\le l\le N}\bar{\alpha}_l,
\quad
\eta:=\max_{1\le l\le N}\delta_l,
\]
and for any $\ell>0$, define
\begin{equation}
\ThetaB(\ell):=1-\nu\ML\!\left(-\ell\left(\frac{L_0}{\nu}\right)^\beta\right),
\quad
m(\ell):=\ell-\eta-(\ell+\bar{\lambda})\ThetaB(\ell).
\label{eq:m-ell-def}
\end{equation}
If there exists a comparison parameter $\ell\in(0,\lambda_0]$ such that $m(\ell)>0$, then system \eqref{eq:system} is uniformly $p$th-order Mittag--Leffler ultimately bounded. Specifically, with $c_l>0$ denoting the Laplacian cofactors of $(\mathcal G,(a_{lh}))$ and
\[
\xi:=N^{1-p/2}\min_{1\le l\le N}(c_l\xi_l),
\quad
\varrho:=\max_{1\le l\le N}(c_l\varrho_l),
\quad
\epsilon:=\sum_{l=1}^N c_l\epsilon_l,
\]
for every $\Upsilon\in\left(0,\Upsilon_*(\ell)\right)$ with $\Upsilon_*(\ell)$ and $C_1,C_2>0$ given by \eqref{eq:upsilon-star} and \eqref{eq:A-C1-C2} at $(\lambda,\ThetaB,\varpi)=\left(\ell,\ThetaB(\ell),m(\ell)\right)$, one has
\begin{equation}
|z(t)|^p
\le
\left(\frac{C_1\varrho}{\xi}\|\zeta\|^p+\frac{C_2\epsilon}{\xi}\right)
\ML\left(-\Upsilon(t-t_0)^\beta\right)
+\frac{\epsilon}{\xi\left[m(\ell)+\eta\right]},
\quad
t\ge t_0,
\label{eq:thm-lyap-explicit}
\end{equation}
and the asymptotic ultimate bound
\[
\limsup_{t\to\infty}|z(t)|^p
\le
\frac{\epsilon}{\xi\left[m(\ell)+\eta\right]}
=
\frac{\epsilon}{\xi\left[\ell-(\ell+\bar{\lambda})\ThetaB(\ell)\right]}.
\]
If $\epsilon_l=0$ for all $l=1,\dots,N$, then system \eqref{eq:system} is uniformly $p$th-order Mittag--Leffler stable.
\end{theorem}

\begin{proof}
Let $c_l>0$ be the cofactors associated with $(\mathcal G,(a_{lh}))$, and construct the Lyapunov function
\[
V(t)=\sum_{l=1}^N c_lW_l\left(t,z_l(t)\right),\quad t\ge\theta t_0.
\]
By \eqref{eq:kirchhoff} and condition {\rm (A3)}, one has
\begin{equation}
\sum_{l=1}^N\sum_{h=1}^N c_la_{lh}R_{lh}
=
\sum_{Q\in\mathfrak U(\mathcal G)} W(Q)\sum_{(h,l)\in\mathcal E(\mathcal C_Q)}R_{lh}
\le0.
\label{eq:coupling_nonpositive}
\end{equation}
Since $p\ge2$, by Hölder's inequality and condition {\rm (A1)}, for all $t\ge\theta t_0$, we have
\begin{equation}
\xi|z(t)|^p
\le\min_{1\le l\le N}(c_l\xi_l)\sum_{l=1}^N|z_l(t)|^p
\le V(t)
\le\max_{1\le l\le N}(c_l\varrho_l)\sum_{l=1}^N|z_l(t)|^p
\le\varrho|z(t)|^p.
\label{eq:V_bounds}
\end{equation}

Since $V(t)\ge0$ and $0<\ell\le\lambda_0=\min_{1\le l\le N}\alpha_l$, for a.e.\ $t\in\Ctrl$, from \eqref{eq:thm33_control} and \eqref{eq:coupling_nonpositive}, we obtain
\begin{align*}
\Cdb V(t)
&\le
-\sum_{l=1}^N c_l\alpha_lW_l\left(t,z_l(t)\right)
+\frac{1}{\Ew(t)}
\sum_{l=1}^N c_l\delta_lW_l\left(\theta t,z_l(\theta t)\right)
+\epsilon\\
&\le
-\lambda_0 V(t)
+\frac{\eta}{\Ew(t)}
\sup_{\theta t\le s\le t}V(s)
+\epsilon\\
&\le
-\ell V(t)
+\frac{\eta}{\Ew(t)}
\sup_{\theta t\le s\le t}V(s)
+\epsilon.
\end{align*}
Similarly, for a.e.\ $t\in\Rest$, from \eqref{eq:thm33_rest} and \eqref{eq:coupling_nonpositive}, it follows that
\[
\Cdb V(t)
\le
\bar\lambda V(t)
+\frac{\eta}{\Ew(t)}
\sup_{\theta t\le s\le t}V(s)
+\epsilon.
\]
From \eqref{eq:V_bounds}, we also have $J=\sup_{\theta t_0\le s\le t_0}V(s)\le\varrho\|\zeta\|^p$. Therefore, all conditions of Theorem~\ref{lem:halanay} are satisfied for $V(t)$ with reference kernel parameter $\lambda=\ell$. By Theorem~\ref{lem:halanay} and \eqref{eq:V_bounds}, we obtain \eqref{eq:thm-lyap-explicit} and the asymptotic ultimate bound. When $\epsilon_l=0$ for all $l$, we have $\epsilon=0$, and hence system \eqref{eq:system} is uniformly $p$th-order Mittag--Leffler stable.
\end{proof}

\begin{remark}\label{rem:reference-kernel}
In Theorem~\ref{thm:lyap}, separating the Volterra reference parameter $\ell\in(0,\lambda_0]$ from the raw control dissipation $\lambda_0=\min_{1\le l\le N}\alpha_l$ avoids an artificial high-gain penalty. Fixing $\ell=\lambda_0$ causes the rest-interval penalty $(\lambda_0+\bar\lambda)\ThetaB(\lambda_0)$ in \eqref{eq:m-ell-def} to grow with the feedback gain, whereas optimizing over $\ell\in(0,\lambda_0]$ ensures that $\sup_{0<\ell\le\lambda_0}m(\ell)$ is non-decreasing in $\lambda_0$. With the remaining coefficients fixed, any reference parameter that certifies stability at a given feedback gain remains admissible at every larger gain.
\end{remark}

Specializing Theorem~\ref{thm:lyap} to $W_l(t,z_l)=|z_l|^p$ yields a coefficient-type criterion expressed directly in terms of the drift and coupling parameters.

\begin{theorem}
\label{thm:coeff}
Let $\sigma>0$, and assume \eqref{eq:acr} and \eqref{eq:standing}. Suppose there exist constants $\phi_l\in\Rset$, $\psi_l\ge0$, and $\Lambda_{lh}^{(q)}>0$ such that for all $t\ge t_0$ and $z_l,\bar z_l,z_h\in\Rset^d$,
\begin{align}
z_l^\top f_l(t,z_l,\bar z_l)
&\le
\phi_l|z_l|^2
+
\psi_l\Ew(t)^{-2/p}|\bar z_l|^2,
\label{eq:drift_condition}
\\
\left|T_{lh}^{(q)}(z_l,z_h)\right|
&\le
\Lambda_{lh}^{(q)}
\left(|z_l|+|z_h|\right).
\label{eq:coupling_condition}
\end{align}
Define the aggregate coupling weights and row sums
\begin{equation}
a_{lh}:=\sum_{q=1}^{M}b_{lh}^{(q)}\Lambda_{lh}^{(q)},
\quad
A_l:=\sum_{h=1}^{N}a_{lh},
\label{eq:beta_lh_def}
\end{equation}
and assume that the aggregate digraph $(\mathcal G,(a_{lh}))$ is strongly connected with Laplacian cofactors $c_l>0$. For any $\varsigma>0$, set
\begin{equation}
q_l:=p\phi_l+(p-2)\psi_l+2pA_l+(p-1)\varsigma^{p/(p-1)},
\label{eq:ql_def}
\end{equation}
\begin{equation}
\alpha_l:=p\pi_l-q_l,
\quad
\bar\alpha_l:=\max\{0,q_l\},
\quad
\delta_l:=2\psi_l.
\label{eq:coefficients_theorem34}
\end{equation}
Suppose that $\alpha_l>0$ for all $l=1,\dots,N$, and let $\lambda_0:=\min_{1\le l\le N}\alpha_l$, $\bar\lambda:=\max_{1\le l\le N}\bar\alpha_l$, and $\eta:=\max_{1\le l\le N}\delta_l$. If there exists $\ell\in(0,\lambda_0]$ such that
\[
m(\ell)=\ell-\eta-(\ell+\bar\lambda)\ThetaB(\ell)>0,
\]
then system \eqref{eq:system} is uniformly $p$th-order Mittag--Leffler ultimately bounded with decay parameter $\Upsilon\in\left(0,\Upsilon_*(\ell)\right)$ and asymptotic ultimate bound
\begin{equation}
\limsup_{t\to\infty}|z(t)|^p
\le
\frac{\varsigma^{-p}\dbar^p\sum_{l=1}^N c_l}
{N^{1-p/2}\left(\min_{1\le l\le N}c_l\right)\left[\ell-(\ell+\bar\lambda)\ThetaB(\ell)\right]}.
\label{eq:coeff-ultimate-bound}
\end{equation}
If $\dbar=0$, then system \eqref{eq:system} is uniformly $p$th-order Mittag--Leffler stable.
\end{theorem}

\begin{proof}
Let $W_l(t,z_l)=|z_l|^p$. Clearly, condition {\rm (A1)} of Theorem~\ref{thm:lyap} holds with $\xi_l=\varrho_l=1$. By \cite{chen2017iet,gomoyunov2018}, for a.e.\ $t>t_0$, one has
\begin{equation}
\Cdb |z_l|^p
\le
p|z_l|^{p-2}z_l^\top\Cdb z_l
=
p|z_l|^{p-2}z_l^\top\left(f_l+\sum_{q=1}^M\sum_{h=1}^N b_{lh}^{(q)}T_{lh}^{(q)}(z_l,z_h)+u_l(t,z_l)+d_l\right).
\label{eq:caputo_power}
\end{equation}
Using \eqref{eq:drift_condition}, \eqref{eq:coupling_condition}, $|d_l(t)|\le\dbar$, and Young's inequality, we obtain
\begin{align}
p|z_l|^{p-2}z_l^\top f_l
&\le p\phi_l|z_l|^p+p\psi_l\Ew(t)^{-2/p}|z_l|^{p-2}|\bar z_l|^2
\le \left[p\phi_l+(p-2)\psi_l\right]|z_l|^p+\frac{2\psi_l}{\Ew(t)}|\bar z_l|^p,
\label{eq:drift_estimate}\\
p|z_l|^{p-2}z_l^\top\sum_{q=1}^M\sum_{h=1}^N b_{lh}^{(q)}T_{lh}^{(q)}
&\le p|z_l|^{p-1}\sum_{h=1}^N a_{lh}\left(|z_l|+|z_h|\right)
\le (2p-1)A_l|z_l|^p+\sum_{h=1}^N a_{lh}|z_h|^p\notag\\
&= 2pA_l|z_l|^p+\sum_{h=1}^N a_{lh}\left(|z_h|^p-|z_l|^p\right),
\label{eq:coupling_estimate_1}\\
p|z_l|^{p-2}z_l^\top d_l(t)
&\le p|z_l|^{p-1}\dbar
\le (p-1)\varsigma^{p/(p-1)}|z_l|^p+\varsigma^{-p}\dbar^p.
\label{eq:disturbance_estimate}
\end{align}
Let $R_{lh}=|z_h|^p-|z_l|^p$. Along every directed cycle $C$ of $\mathcal G$, we have $\sum_{(h,l)\in\mathcal E(C)}R_{lh}=0$, so condition {\rm (A3)} of Theorem~\ref{thm:lyap} holds. For $t\in\Ctrl$, substituting $u_l(t,z_l)=-\pi_l z_l(t)$ into \eqref{eq:caputo_power}--\eqref{eq:disturbance_estimate} yields
\[
\Cdb W_l\left(t,z_l(t)\right)
\le -\alpha_l W_l\left(t,z_l(t)\right)
+\frac{\delta_l}{\Ew(t)}W_l\left(\theta t,z_l(\theta t)\right)
+\sum_{h=1}^N a_{lh}R_{lh}+\varsigma^{-p}\dbar^p.
\]
Similarly, for $t\in\Rest$ with $u_l(t,z_l)=0$,
\[
\Cdb W_l\left(t,z_l(t)\right)
\le \bar\alpha_l W_l\left(t,z_l(t)\right)
+\frac{\delta_l}{\Ew(t)}W_l\left(\theta t,z_l(\theta t)\right)
+\sum_{h=1}^N a_{lh}R_{lh}+\varsigma^{-p}\dbar^p.
\]
Hence condition {\rm (A2)} of Theorem~\ref{thm:lyap} is satisfied with $\epsilon_l=\varsigma^{-p}\dbar^p$, and Theorem~\ref{thm:lyap} gives \eqref{eq:coeff-ultimate-bound}. When $\dbar=0$, we have $\epsilon_l=0$, so system \eqref{eq:system} is uniformly $p$th-order Mittag--Leffler stable.
\end{proof}

\begin{remark}\label{rem:graph-comparison}
In \eqref{eq:beta_lh_def}, $a_{lh}=\sum_{q=1}^{M}b_{lh}^{(q)}\Lambda_{lh}^{(q)}>0$ holds whenever $b_{lh}^{(q)}>0$ for at least one channel $q$. As in multi-link graph aggregation conditions \cite{xu2021tnnls}, Theorem~\ref{thm:coeff} requires strong connectivity only for the aggregate graph $(\mathcal G,(a_{lh}))$ rather than for individual channel subgraphs $(\mathcal G,(b_{lh}^{(q)}))$, while allowing distinct channel interaction maps $T_{lh}^{(q)}$ with channel-dependent Lipschitz bounds $\Lambda_{lh}^{(q)}$.

Structurally, Theorem~\ref{thm:lyap} uses Kirchhoff's matrix-tree identity \eqref{eq:kirchhoff} to aggregate general edge terms $R_{lh}$ satisfying the cycle-sum condition {\rm (A3)}. In Theorem~\ref{thm:coeff}, the edge term specializes to the vertex difference $R_{lh}=W_h-W_l$ with $W_l=|z_l|^p$, so the Laplacian cofactor weights $c_l>0$ eliminate the column sums $C_l:=\sum_{h=1}^N a_{hl}$ and leave each node coefficient $q_l$ dependent only on its row sum $A_l=\sum_{h=1}^N a_{lh}$ in \eqref{eq:ql_def}. When $(\mathcal G,(a_{lh}))$ is not strongly connected, summing with equal weights $c_l=1$ on $V(t)=\sum_{l=1}^N W_l(t,z_l(t))$ gives
\[
\sum_{l,h=1}^N a_{lh}(W_h-W_l)=\sum_{l=1}^N(C_l-A_l)W_l,
\qquad q_l^{\rm eq}=q_l+C_l-A_l.
\]
Recomputing $\alpha_l$ and $\bar\alpha_l$ in \eqref{eq:coefficients_theorem34} with $q_l^{\rm eq}$ in place of $q_l$ (and setting $c_l=1$ in \eqref{eq:coeff-ultimate-bound}) allows Theorem~\ref{lem:halanay} to be invoked directly without requiring strong connectivity.
\end{remark}

\section{Fractional pantograph oscillators}\label{sec:app}

As an application of Theorem~\ref{thm:coeff}, consider a multi-link network of coupled fractional pantograph oscillators with node state $Z_l=(x_l,y_l)^\top\in\Rset^2$ and delayed state $\bar Z_l=Z_l(\theta t)$:
\begin{equation}
\begin{split}
\Cdb x_l={}&y_l-\varepsilon_lx_l
-\pi_lx_l{\bf1}_{\Ctrl}(t),\\
\Cdb y_l={}&(\varepsilon_l-\gamma_l)y_l
+(\varepsilon_l\gamma_l-\varepsilon_l^2-1)x_l
-\frac{v_l}{\Ew(t)}x_l(\theta t)\\
&+\sum_{q=1}^M\sum_{h=1}^N b_{lh}^{(q)}g_q(Z_l,Z_h)
-\pi_ly_l{\bf1}_{\Ctrl}(t)+d_l(t),
\end{split}
\label{eq:oscillator}
\end{equation}
where $\gamma_l\in\Rset$ is the damping (or negative-damping) coefficient, $v_l\ge0$ is the pantograph feedback coefficient, $\varepsilon_l\in\Rset$ is a coordinate-shift parameter, $|d_l(t)|\le\dbar$, and $g_q:\Rset^2\times\Rset^2\to\Rset$ is the $q$th-channel coupling function satisfying $g_q(0,0)=0$ and $|g_q(Z_l,Z_h)|\le|Z_l|+|Z_h|$ (such as velocity coupling $g_q(Z_l,Z_h)=y_h-y_l$, position coupling $g_q(Z_l,Z_h)=x_h-x_l$, or saturated coupling $g_q(Z_l,Z_h)=\tanh(y_h-y_l)$). The local drift in \eqref{eq:oscillator} arises from the sequential fractional pantograph oscillator
\[
\Cdb(\Cdb x_l)+\gamma_l\Cdb x_l+x_l
+\frac{v_l}{\Ew(t)}x_l(\theta t)=d_l(t)
\]
via the state transformation $y_l=\Cdb x_l+\varepsilon_lx_l$.

\begin{theorem}\label{thm:osc}
Let $\sigma>0$, and assume that the control schedule satisfies \eqref{eq:acr} and that \eqref{eq:oscillator} is globally well posed with solution components in $\Aclass$. Define
\[
\phi_l=\max\left\{
\frac12|\varepsilon_l\gamma_l-\varepsilon_l^2|-\varepsilon_l,\;
\frac12|\varepsilon_l\gamma_l-\varepsilon_l^2|
+\varepsilon_l-\gamma_l+\frac12v_l
\right\},
\]
\[
a_{lh}=\sum_{q=1}^M b_{lh}^{(q)},\quad
A_l=\sum_{h=1}^N a_{lh},
\]
and suppose $(\mathcal G,(a_{lh}))$ is strongly connected with Laplacian cofactors $c_l>0$. For $\varsigma>0$, set
\[
q_l=2\phi_l+4A_l+\varsigma^2,\quad
\alpha_l=2\pi_l-q_l,\quad
\bar\alpha_l=\max\{0,q_l\},\quad
\delta_l=v_l.
\]
Suppose that $\alpha_l>0$ for all $l=1,\dots,N$, and let $\lambda_0=\min_{1\le l\le N}\alpha_l$, $\bar\lambda=\max_{1\le l\le N}\bar\alpha_l$, and $\eta=\max_{1\le l\le N}\delta_l$. If there exists $\ell\in(0,\lambda_0]$ such that
\begin{equation}
m(\ell)=\ell-\eta-(\ell+\bar\lambda)
\left[1-\nu\ML\left(-\ell(L_0/\nu)^\beta\right)\right]>0,
\label{eq:osccond}
\end{equation}
then system \eqref{eq:oscillator} is uniformly second-order Mittag--Leffler ultimately bounded with decay parameter $\Upsilon\in\left(0,\Upsilon_*(\ell)\right)$ given by \eqref{eq:upsilon-star} at $(\lambda,\ThetaB,\varpi)=\left(\ell,\ThetaB(\ell),m(\ell)\right)$, and its asymptotic Euclidean norm satisfies $\limsup_{t\to\infty}|Z(t)|\le B(\varsigma)$, where
\begin{equation}
B(\varsigma):=
\left[
\frac{\varsigma^{-2}\dbar^2\sum_{l=1}^N c_l}
{\left(\min_{1\le l\le N}c_l\right)\left[\ell-\left(\ell+\bar\lambda(\varsigma)\right)\ThetaB(\ell)\right]}
\right]^{1/2}.
\label{eq:B-varsigma}
\end{equation}
If $\dbar=0$, then system \eqref{eq:oscillator} is uniformly Mittag--Leffler stable.
\end{theorem}

\begin{proof}
We rewrite \eqref{eq:oscillator} in the general network form \eqref{eq:system} with $p=2$, $D_l(t)=(0,d_l(t))^\top$, and $T_{lh}^{(q)}(Z_l,Z_h)=(0,g_q(Z_l,Z_h))^\top$. Clearly, $|D_l(t)|\le\dbar$ and $|T_{lh}^{(q)}(Z_l,Z_h)|=|g_q(Z_l,Z_h)|\le|Z_l|+|Z_h|$, so \eqref{eq:coupling_condition} holds with $\Lambda_{lh}^{(q)}=1$. For the drift $F_l(t,Z_l,\bar Z_l)$, using $|x_ly_l|\le(x_l^2+y_l^2)/2$ and $\Ew(t)\ge1$, one has
\begin{align*}
Z_l^\top F_l(t,Z_l,\bar Z_l)
&=-\varepsilon_lx_l^2+(\varepsilon_l-\gamma_l)y_l^2
+(\varepsilon_l\gamma_l-\varepsilon_l^2)x_ly_l
-\frac{v_l}{\Ew(t)}x_l(\theta t)y_l\\
&\le\left(\frac12|\varepsilon_l\gamma_l-\varepsilon_l^2|-\varepsilon_l\right)x_l^2
+\left(\frac12|\varepsilon_l\gamma_l-\varepsilon_l^2|+\varepsilon_l-\gamma_l+\frac12 v_l\right)y_l^2
+\frac{v_l}{2\Ew(t)}x_l(\theta t)^2\\
&\le\phi_l|Z_l|^2+\frac{v_l}{2\Ew(t)}|\bar Z_l|^2.
\end{align*}
Thus \eqref{eq:drift_condition} holds with $p=2$ and $\psi_l=v_l/2$. By Theorem~\ref{thm:coeff} with $p=2$, we obtain \eqref{eq:osccond}, \eqref{eq:B-varsigma}, and uniform Mittag--Leffler stability when $\dbar=0$.
\end{proof}

\begin{remark}\label{rem:network-unweighted}
By Corollary~\ref{cor:unweighted}, when $\sigma=0$ ($\Ew(t)\equiv1$), Theorems~\ref{thm:lyap}, \ref{thm:coeff}, and \ref{thm:osc} remain valid whenever there exists $\ell\in(0,\lambda_0]$ such that $\tilde m(\ell):=\ell-\kappa_\beta(\theta)\eta-(\ell+\bar\lambda)\ThetaB(\ell)>0$, for every $\Upsilon\in\left(0,\tilde\Upsilon_*(\ell)\right)$ defined by \eqref{eq:gamma-tilde} at $(\lambda,\ThetaB)=\left(\ell,\ThetaB(\ell)\right)$. In Theorem~\ref{thm:lyap}, the state bound \eqref{eq:thm-lyap-explicit} takes the form
\begin{equation}
|z(t)|^p
\le
\frac{\varrho}{\xi}\left(1+\frac{2}{\tilde\gamma(\Upsilon;\ell)}\right)
\|\zeta\|^p\ML\left(-\Upsilon(t-t_0)^\beta\right)
+\frac{\epsilon}{\xi\, m(\ell)},
\quad
t\ge t_0,
\label{eq:thm-lyap-unweighted}
\end{equation}
and the asymptotic ultimate bounds in \eqref{eq:thm-lyap-explicit}, \eqref{eq:coeff-ultimate-bound}, and \eqref{eq:B-varsigma} hold with $m(\ell)+\eta$ replaced by $m(\ell)=\ell-\eta-(\ell+\bar\lambda)\ThetaB(\ell)$.
\end{remark}

\begin{remark}\label{rem:regularity-class}
For the oscillator example in Section~\ref{sec:numerical} (where $\beta=0.92$, the initial history $\zeta$ is affine on $[\theta t_0,t_0]$, the channel couplings are linear, and the disturbance $d_l(t)$ is smooth), each solution component belongs to the regularity class $\Aclass$ on $[t_0,\infty)$. Specifically, on any finite horizon $[t_0,T]$, the control schedule has finitely many switching instants $\tau_1<\dots<\tau_K$ in $(t_0,T]$, and since $\theta t<t$ for all $t\ge t_0$, the pantograph state $x_l(\theta t)$ is continuous on $[t_0,T]$. Writing \eqref{eq:oscillator} in its equivalent Volterra integral form $Z(t)=Z(t_0)+\RLI{\beta}\Phi(t)$ \cite[Chapter~6]{diethelm2010}, the right-hand side $\Phi(t)$ has finite jumps $\Delta_k=\Phi(\tau_k^+)-\Phi(\tau_k^-)$ only at $\tau_1,\dots,\tau_K$. Subtracting the step jumps $\sum_{k=1}^K\Delta_k{\bf1}_{[\tau_k,\infty)}(t)$ from $\Phi(t)$ leaves a continuous remainder $\tilde\Phi(t)$ that is $\beta$-Hölder on $[t_0,T]$. Each step jump contributes $\Delta_k(t-\tau_k)_+^\beta/\Gamma(1+\beta)$ to $Z(t)$, which is locally absolutely continuous on $[t_0,\infty)$ and smooth on $(\tau_k,\infty)$ (hence left locally Lipschitz at every $t>t_0$, while its integrable right-hand derivative $O\left((t-\tau_k)^{\beta-1}\right)$ at $\tau_k^+$ is accommodated by $\Aclass$); meanwhile, since $2\beta=1.84>1$, the fractional integral $\RLI{\beta}\tilde\Phi(t)$ of the $\beta$-Hölder remainder is continuously differentiable on $(t_0,T]$. Consequently, $x_l,y_l$ and $W_l(t,Z_l)=|Z_l|^2$ belong to $\Aclass$ on $[t_0,\infty)$. The same regularity argument applies to every Lipschitz initial history. On each finite time interval, the linear Volterra solution map depends continuously on the history in the supremum norm. Since Lipschitz histories are dense in the space of continuous histories and the constants in the stability estimate are independent of the history, the estimate extends to all continuous initial histories.
\end{remark}

\section{Numerical example}\label{sec:numerical}

\begin{figure}[!htbp]
\centering
\includegraphics[width=0.3\linewidth]
{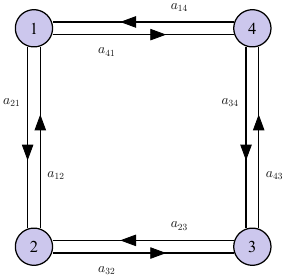}
\caption{Topology of the strongly connected aggregate coupling graph $B=B^{(1)}+B^{(2)}$.}
\label{fig:network-topology}
\end{figure}

Consider the four-node, two-channel oscillator network \eqref{eq:oscillator} with $N=4$, $M=2$, and channel adjacency matrices
\[
B^{(1)}=\begin{pmatrix}
0&0.08&0&0.04\\
0&0&0.07&0\\
0&0&0&0.06\\
0&0&0&0
\end{pmatrix},\quad
B^{(2)}=\begin{pmatrix}
0&0&0&0\\
0.03&0&0&0\\
0&0.04&0&0\\
0.05&0&0.02&0
\end{pmatrix}.
\]
Because $B^{(1)}$ is strictly upper triangular and $B^{(2)}$ is strictly lower triangular, neither channel subgraph is strongly connected on its own. However, since $\Lambda_{lh}^{(q)}=1$, the aggregate weight matrix
\[
(a_{lh})=B=B^{(1)}+B^{(2)}=\begin{pmatrix}
0&0.08&0&0.04\\
0.03&0&0.07&0\\
0&0.04&0&0.06\\
0.05&0&0.02&0
\end{pmatrix}
\]
forms a strongly connected digraph (Fig.~\ref{fig:network-topology}), illustrating Remark~\ref{rem:graph-comparison}.

\begin{figure}[htbp]
\centering
\includegraphics[width=\linewidth]
{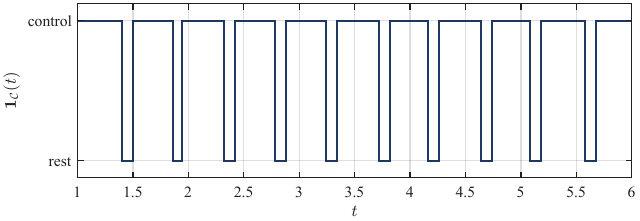}
\caption{Intermittent-control indicator ${\bf1}_{\Ctrl}(t)$ over the first five time units.}
\label{fig:schedule}
\end{figure}

\paragraph{Aperiodic schedule and baseline verification}
Choose the average control rate $\nu=0.8$ and the control intervals $[t_m,s_m)=[\tau_m,\tau_m+0.8T_m)$ with rest intervals $[s_m,t_{m+1})=[\tau_m+0.8T_m,\tau_{m+1})$, where $\tau_0=t_0=1$, $\tau_{m+1}=\tau_m+T_m$, and
\[
T_m=0.425+0.075\sin^2\left(\sqrt2(m+1)\right),\quad m\ge0.
\]
The irrational frequency $\sqrt{2}$ generates an aperiodic sequence of cycle lengths in $[0.425,0.5]$ (52 cycles over $t\in[1,25]$, shown in Fig.~\ref{fig:schedule}). Define $H(t)=|\Ctrl\cap[t_0,t)|-\nu(t-t_0)$. Within each cycle, $H(t)$ increases from $0$ to $\nu(1-\nu)T_m$ during the control interval and decreases to $0$ during the rest interval. Since $T_m\le0.5$, we have $0\le H(t)\le0.08$ for all $t\ge t_0$, and hence
\[
|\Ctrl\cap[s,t)|-\nu(t-s)=H(t)-H(s)\ge-0.08,\quad t_0\le s<t.
\]
Thus condition \eqref{eq:acr} holds with $L_0=0.08$.

Set the system parameters as
\[
\beta=0.92,\quad\theta=0.75,\quad\sigma=0.8,\quad
\varepsilon_l=0,\quad\varsigma=0.1,\quad\pi_l=3,\quad\dbar=0,
\]
\[
(\gamma_l)=
\begin{pmatrix}0.18&0.20&0.15&0.22\end{pmatrix}^\top,
\quad
(v_l)=
\begin{pmatrix}0.72&0.68&0.75&0.80\end{pmatrix}^\top.
\]
Note that $v_l>2\gamma_l$ at every node, so we have $(\phi_l)=(0.18,0.14,0.225,0.18)$ and $(A_l)=(0.12,0.10,0.10,0.07)$, from which one obtains
\begin{equation}
(q_l)=(0.85,\;0.69,\;0.86,\;0.65),
\label{eq:num-q}
\end{equation}
\begin{equation}
(\alpha_l)=(5.15,\;5.31,\;5.14,\;5.35),\quad
(\bar\alpha_l)=(q_l),\quad
(\delta_l)=(0.72,\;0.68,\;0.75,\;0.80).
\label{eq:num-alpha}
\end{equation}
Consequently, $\lambda_0=5.14$, $\bar\lambda=0.86$, and $\eta=0.80$. Taking the comparison parameter $\ell=\lambda_0=5.14$ in Theorem~\ref{thm:osc} gives
\begin{equation}
\ThetaB(\lambda_0)=1-\nu\ML\left(-\lambda_0(L_0/\nu)^\beta\right)=0.569601,
\label{eq:num-theta}
\end{equation}
\begin{equation}
\varpi=m(\lambda_0)=\lambda_0-\eta-(\lambda_0+\bar\lambda)\ThetaB(\lambda_0)
\approx0.922395>0.
\label{eq:numerical-margin}
\end{equation}
For comparison, summing with equal weights $c_l=1$ as in Remark~\ref{rem:graph-comparison} produces column sums $(C_l)=(0.08,0.12,0.09,0.10)$ and adjusted node coefficients $(q_l^{\rm eq})=(0.81,0.71,0.85,0.68)$, so that $(\lambda_0^{\rm eq},\bar\lambda^{\rm eq},m^{\rm eq}(\lambda_0^{\rm eq}))=(5.15,0.85,0.929379)$ versus $(5.14,0.86,0.922395)$ under the cofactor weights. By Theorem~\ref{thm:osc}, system \eqref{eq:oscillator} achieves uniform Mittag--Leffler stability with decay parameter $\Upsilon\in\left(0,\Upsilon_*(\lambda_0)\right)$, where $\Upsilon_*(\lambda_0)=\min\{0.223457,0.613943\}=0.223457$. For $(\beta,\theta)=(0.92,0.75)$, the asymptotic dilation ratio is $\theta^{-\beta}\approx1.3030$ and \ref{app:kappa-bound} establishes the certified global enclosure $1.66779\le\kappa_\beta(\theta)\le1.66800$ on $[0,\infty)$ (with the peak attained near $y\approx4.094$). Using the certified upper bound $\kappa_\beta(\theta)\le1.66800$ at $\ell=\lambda_0=5.14$ yields the guaranteed unweighted margin $\tilde m(\lambda_0)\ge0.38799>0$ and decay bound $\tilde\Upsilon_*(\lambda_0)\ge0.20445$ in Corollary~\ref{cor:unweighted} and Remark~\ref{rem:network-unweighted}; thus Mittag--Leffler stability is also rigorously certified for the unweighted constant-coefficient pantograph network ($\sigma=0$, $\Ew(t)\equiv1$).

\begin{figure}[htbp]
\centering
\includegraphics[width=\linewidth]
{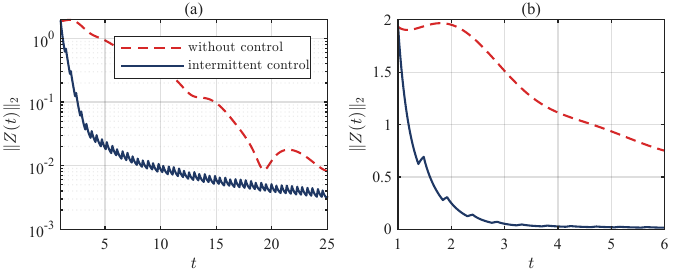}
\caption{Euclidean state norms $|Z(t)|$ with and without intermittent control.}
\label{fig:norm-comparison}
\end{figure}
\begin{figure}[htbp]
\centering
\includegraphics[width=\linewidth]
{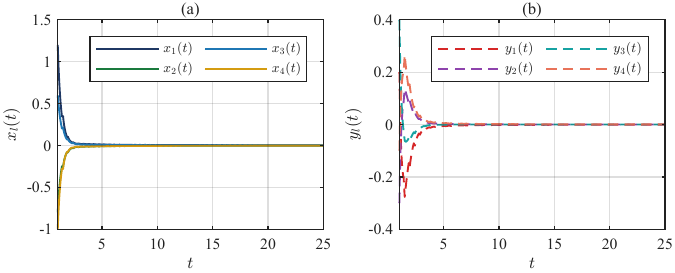}
\caption{Trajectories of the controlled oscillator components $x_l(t)$ and $y_l(t)$.}
\label{fig:controlled-states}
\end{figure}

\paragraph{Discretization details and comparison against memory resetting}
Trajectories are computed on uniform grids $t_n=t_0+nh$ using the fixed-memory L1 approximation of the Caputo derivative:
\begin{equation*}
\Cdb Z(t_n)\approx
\frac{1}{\Gamma(2-\beta)h^\beta}
\left[Z_n-Z_{n-1}
+\sum_{j=1}^{n-1}
\left((j+1)^{1-\beta}-j^{1-\beta}\right)
(Z_{n-j}-Z_{n-j-1})\right].
\end{equation*}
At each step $t_n$, the non-delayed linear terms and the active feedback $-\pi_l{\bf1}_{\Ctrl}(t_n)$ are solved implicitly, the pantograph state $x_l(\theta t_n)$ is evaluated from the initial history when $\theta t_n\le t_0$ and by piecewise linear interpolation over $\{t_0,\dots,t_{n-1}\}$ when $\theta t_n>t_0$ (which is strictly causal since $\theta t_n\le t_{n-1}$ for all $n\ge1$ whenever $h\le(1-\theta)t_0/\theta=1/3$), and $\Ew(t_n)$ is evaluated via Kahan-compensated series summation to relative tolerance $5\times10^{-14}$. Take the baseline step $h=0.02$ on $t\in[1,25]$ with initial history
\[
\begin{aligned}
x(s)&=x_0+0.08(s-t_0)(1,-1,0.5,-0.5)^\top,\\
y(s)&=y_0+0.05(s-t_0)(-1,0.5,1,-0.5)^\top,
\quad s\in[\theta t_0,t_0],
\end{aligned}
\]
where $x_0=(1.2,-0.8,0.6,-1.0)^\top$ and $y_0=(0.2,-0.3,0.4,-0.1)^\top$.

As shown in Fig.~\ref{fig:norm-comparison}, the open-loop trajectory under the positive-damping baseline parameters also decays, and intermittent control accelerates convergence so that $|Z(t)|$ remains below $10^{-1}$ after $t=2.54$ and below $10^{-2}$ after $t=9.88$ over the simulated interval, compared with $t=14.90$ and $t=24.14$ without control. The integrated norm ratio
\[
\mathcal R_h=
\frac{\int_1^{25}|Z_{{\rm c},h}(t)|\,dt}
{\int_1^{25}|Z_{{\rm u},h}(t)|\,dt}
\]
is $0.09954$ at $h=0.02$, representing a $90.0\%$ reduction in accumulated state magnitude, with controlled component trajectories shown in Fig.~\ref{fig:controlled-states} ($\max_l|x_l(25)|=2.04\times10^{-3}$ and $\max_l|y_l(25)|=4.64\times10^{-4}$). Table~\ref{tab:mesh-refinement} shows modest sensitivity across the tested mesh refinements $h\in\{0.04,0.02,0.01,0.005\}$: across the three finer meshes $h\in\{0.02,0.01,0.005\}$, $\mathcal R_h$ varies within $4.1\%$ and $|Z_{{\rm c},h}(25)|$ within $0.5\%$ relative to $h=0.005$. The slight non-monotonicity in $|Z_{{\rm c},h}(25)|$ is likely attributable to switching-instant discretization on uniform grids, since the irrational switching instants $\tau_m+0.8T_m$ do not align with grid nodes.

\begin{table}[!htbp]
\centering
\caption{Mesh sensitivity of the fixed-memory L1 scheme for the baseline network ($\pi_l=3$) and the negative-damping network ($\pi_l=4$).}
\label{tab:mesh-refinement}
\setlength{\tabcolsep}{4pt}
\begin{tabular}{ccccc}
\hline
$h$ & $\mathcal R_h$ (baseline) & $|Z_{{\rm c},h}(25)|$ (baseline) & $|Z_{{\rm u},h}(25)|$ (neg.\ damping) & $|Z_{{\rm c},h}(25)|$ (neg.\ damping)\\
\hline
0.040 & 0.107008 & 0.003530 & 18.6600 & 0.002763\\
0.020 & 0.099537 & 0.003302 & 22.9036 & 0.002537\\
0.010 & 0.096993 & 0.003297 & 25.2458 & 0.002535\\
0.005 & 0.095638 & 0.003311 & 26.4380 & 0.002546\\
\hline
\end{tabular}
\end{table}

\begin{figure}[htbp]
\centering
\includegraphics[width=\linewidth]
{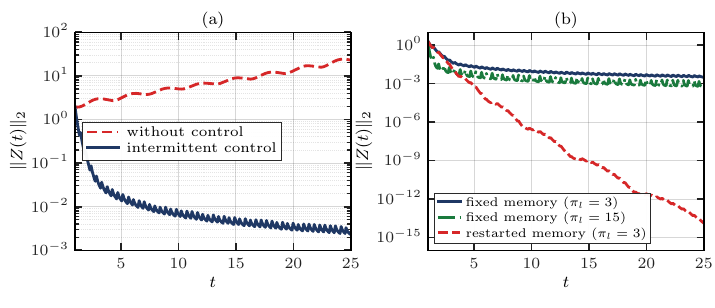}
\caption{(a) Open-loop growth and closed-loop stabilization for the negative-damping oscillator network with heterogeneous channel couplings ($g_1=y_h-y_l$, $g_2=x_h-x_l$, $\pi_l=4$). (b) Semilogy comparison of fixed-memory trajectories ($\pi_l=3$ and $\pi_l=15$) and the switching-restarted short-memory trajectory ($\pi_l=3$) on the baseline network.}
\label{fig:unstable-and-memory}
\end{figure}

\paragraph{Stabilization of a negative-damping network and comparison with memory resetting}
To examine stabilization under negative damping when the channel interactions cannot be represented by $B^{(1)}+B^{(2)}$ with a single common coupling map, we next consider heterogeneous channel couplings $g_1(Z_l,Z_h)=y_h-y_l$ on $B^{(1)}$ and $g_2(Z_l,Z_h)=x_h-x_l$ on $B^{(2)}$ with negative damping coefficients and pantograph gains
\[
(\gamma_l)=\begin{pmatrix}-0.48&-0.42&-0.50&-0.45\end{pmatrix}^\top,\quad
(v_l)=\begin{pmatrix}0.40&0.36&0.42&0.38\end{pmatrix}^\top,
\]
and control gain $\pi_l=4$ (all other parameters and the initial history remain as above; by Remark~\ref{rem:regularity-class}, the affine initial history on $[\theta t_0,t_0]$ and piecewise smooth coefficients ensure $Z_l\in\Aclass$). Since $v_l/\Ew(t)\to0$ as $t\to\infty$, the limiting delay-free ($v_l=0$) coupled open-loop state matrix $A_{\rm open}\in\Rset^{8\times8}$ has four complex-conjugate eigenvalue pairs $0.2360\pm0.9725i$, $0.2123\pm1.0191i$, $0.1941\pm0.9727i$, and $0.1576\pm1.0241i$; every eigenvalue $\mu$ lies in the Matignon unstable sector $|\arg\mu|\in[1.333,1.418]<\beta\pi/2\approx1.445$, so the limiting delay-free open-loop system is unstable by the Matignon criterion. For the full pantograph system, simulations across $h\in\{0.04,0.02,0.01,0.005\}$ show that the open-loop trajectory exhibits sustained growth over the simulated horizon (Fig.~\ref{fig:unstable-and-memory}(a) and Table~\ref{tab:mesh-refinement}): the open-loop norm $|Z_{\rm u}(t)|$ increases from $1.934$ at $t=1$ to $(5.010,8.982,22.904)$ at $t=(10,15,25)$ for $h=0.02$, and to $(5.200,9.507,25.246)$ for $h=0.01$ and $(5.293,9.766,26.438)$ for $h=0.005$. Under intermittent feedback with $\pi_l=4$, Theorem~\ref{thm:osc} with $\ell=\lambda_0=6.15$ gives $(\phi_l)=(0.68,0.60,0.71,0.64)$, $(q_l)=(1.85,1.61,1.83,1.57)$, $\bar\lambda=1.85$, $\eta=0.42$, $\ThetaB(\lambda_0)=0.617206$, and $m(\lambda_0)=0.792355>0$ (with certified unweighted margin $\tilde m(\lambda_0)\ge0.51179>0$ and $\tilde\Upsilon_*(\lambda_0)\ge0.29962$ by Corollary~\ref{cor:unweighted}, Remark~\ref{rem:network-unweighted}, and \ref{app:kappa-bound}), guaranteeing uniform Mittag--Leffler stability. Consistently, the intermittently controlled trajectory in Fig.~\ref{fig:unstable-and-memory}(a) decays to $|Z_{\rm c}(t)|=(6.674,4.735,2.537)\times10^{-3}$ at $t=(10,15,25)$ for $h=0.02$, and to $(6.639,4.786,2.535)\times10^{-3}$ for $h=0.01$ and $(6.577,4.765,2.546)\times10^{-3}$ for $h=0.005$ (for the unweighted case $\sigma=0$, $|Z_{\rm u}(25)|$ reaches $18.172$ at $h=0.02$ and $20.556$ at $h=0.01$, whereas $|Z_{\rm c}(25)|$ decays to $2.484\times10^{-3}$ and $2.483\times10^{-3}$, respectively).

Fig.~\ref{fig:unstable-and-memory}(b) further compares the baseline fixed-memory L1 trajectory ($\pi_l=3$) against a switching-restarted short-memory implementation (as modeled in \cite{xu2021tnnls,wei2024tcyb,xu2021matcom} or in the piecewise comparison step of \cite{cai2021chaos}). In the restarted implementation, whenever the grid indicator ${\bf1}_{\Ctrl}(t_n)$ changes state between $t_{n-1}$ and $t_n$, the lower terminal of the L1 difference sum is reset to $t_{n-1}$ with continuous state handoff $Z_{n-1}$, while the pantograph term $x_l(\theta t_n)$ continues to access the full stored trajectory. At $h=0.02$, the restarted-memory norm at $t=25$ drops to $1.34\times10^{-14}$, compared with $3.302\times10^{-3}$ for the fixed-memory L1 solution (with the restarted-to-fixed integrated norm ratio $\int_1^{25}|Z_{{\rm reset},h}(t)|\,dt\big/\int_1^{25}|Z_{{\rm c},h}(t)|\,dt\approx0.7624$); across $h\in\{0.04,0.02,0.01,0.005\}$, the restarted terminal norm remains in $[7.65\times10^{-15},2.59\times10^{-14}]$ whereas the fixed-memory norm stays in $[3.30\times10^{-3},3.53\times10^{-3}]$. This terminal-norm gap over the simulated horizon reflects the structural difference between the two operators: resetting the lower terminal removes the pre-switching history integral across cycles, whereas the fixed-terminal Caputo system retains the nonlocal power-law memory integral from $t_0$.

\paragraph{Comparison with existing certificates on the same data}
Table~\ref{tab:certificate-comparison} applies the available stability certificates to the two configurations above. First, the continuous-dissipation fractional Halanay inequalities \cite{thinhtuan2025sicon,kethang2024jdde} require a drift $-\lambda v(t)$ with $\lambda>0$ at every $t\ge t_0$, whereas both networks have the positive rest-interval growth coefficients $\bar\lambda=0.86$ and $\bar\lambda=1.85$, so their hypotheses are violated. Second, the terminal-reset comparison lemmas \cite{xu2021tnnls,wei2024tcyb,xu2021matcom,cai2021chaos} certify the restarted operator rather than the fixed-terminal one, and Fig.~\ref{fig:unstable-and-memory}(b) shows that the two operators produce terminal norms $1.34\times10^{-14}$ and $3.302\times10^{-3}$ at $t=25$; a decay estimate obtained for the restarted model therefore overstates the decay of the fixed-memory system by more than ten orders of magnitude over this horizon. Third, retaining the fixed terminal but bounding the rest-set integral by the full kernel mass $1/\ell$ (that is, replacing $\ThetaB$ by $1$) gives $\ell-\eta-(\ell+\bar\lambda)=-\eta-\bar\lambda$, which equals $-1.66$ and $-2.27$ for the two networks, independently of the control gain. Only the rest-kernel bound \eqref{eq:restkernel}, with $\ThetaB(\lambda_0)=0.569601$ and $0.617206$, yields the positive margins $0.922395$ and $0.792355$ and hence certifies uniform Mittag--Leffler stability with the Caputo memory kept from $t_0$.

\begin{table}[!htbp]
\centering
\caption{Stability certificates applied to the baseline network ($\pi_l=3$, $\lambda_0=5.14$, $\bar\lambda=0.86$, $\eta=0.80$) and the negative-damping network ($\pi_l=4$, $\lambda_0=6.15$, $\bar\lambda=1.85$, $\eta=0.42$) with $(L_0,\nu)=(0.08,0.80)$.}
\label{tab:certificate-comparison}
\setlength{\tabcolsep}{4pt}
\begin{tabular}{p{0.30\linewidth}p{0.26\linewidth}p{0.18\linewidth}p{0.18\linewidth}}
\hline
Certificate & Key requirement & Baseline & Negative damping\\
\hline
Continuous-dissipation Halanay \cite{thinhtuan2025sicon,kethang2024jdde} & $\lambda>0$ for all $t\ge t_0$ & not applicable ($\bar\lambda>0$) & not applicable ($\bar\lambda>0$)\\
Terminal-reset comparison \cite{xu2021tnnls,wei2024tcyb,xu2021matcom,cai2021chaos} & lower terminal reset at switches & different operator (Fig.~\ref{fig:unstable-and-memory}(b)) & different operator\\
Fixed terminal, full-kernel bound & $\ThetaB$ replaced by $1$ & $-1.66$ (fails) & $-2.27$ (fails)\\
Fixed terminal, rest-kernel bound \eqref{eq:restkernel} (this paper) & $\ThetaB(\lambda_0)<1$ & $+0.922395$ & $+0.792355$\\
\hline
\end{tabular}
\end{table}

\begin{figure}[htbp]
\centering
\includegraphics[width=\linewidth]
{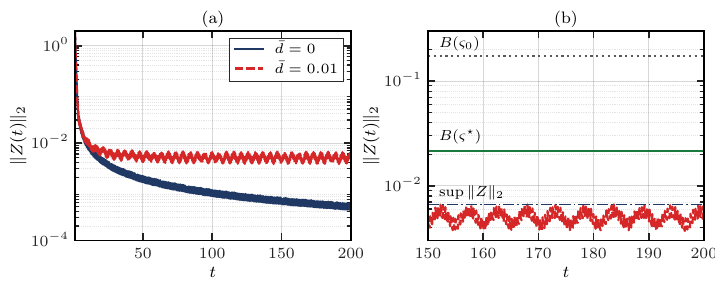}
\caption{State norms and certified ultimate bounds $B(\varsigma)$ under bounded disturbance for the baseline configuration.}
\label{fig:ultimate-radius}
\end{figure}

\paragraph{Ultimate-bound optimization under disturbances and parameter sensitivity}
For the disturbance study, we return to the positive-damping baseline configuration ($g_1=g_2=y_h-y_l$ and $\pi_l=3$) and introduce the bounded external disturbance
\[
d_l(t)=0.01\sin(0.6t+l\pi/5),
\quad \dbar=0.01.
\]
The Laplacian cofactors of $B$ are $(c_l)=(0.384,0.496,0.472,0.624)\times10^{-3}$. By Theorem~\ref{thm:osc} with $\ell=\lambda_0(\varsigma)$, the asymptotic ultimate-bound radius $B(\varsigma)$ in \eqref{eq:B-varsigma} is finite on the feasible interval $0<\varsigma<\varsigma_{\max}\approx1.178125$. By minimizing $B(\varsigma)$ over $\varsigma\in(0,\varsigma_{\max})$, we obtain $\varsigma^\star\approx1.14758$, which reduces $B(\varsigma)$ from $B(0.1)=0.172847$ to $B(\varsigma^\star)=0.021498$ (a $64.65$-fold reduction in $B(\varsigma)^2$). Since the decay is algebraic, we extend the simulation horizon to $t=200$ in Fig.~\ref{fig:ultimate-radius} to separate the transient decay from the disturbed response: the disturbance-free norm decays to $5.07\times10^{-4}$, while the disturbed trajectory satisfies
\[
\sup_{150\le t\le200}|Z(t)|=0.006648<B(\varsigma^\star)=0.021498.
\]

\begin{figure}[htbp]
\centering
\includegraphics[width=\linewidth]
{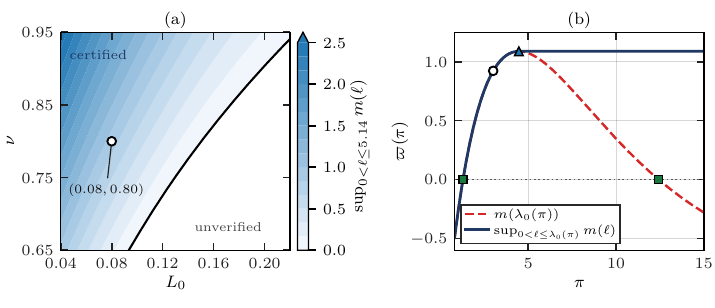}
\caption{(a) Schedule feasibility region $\sup_{0<\ell\le5.14}m(\ell)>0$ in the $(L_0,\nu)$ plane at $\beta=0.92$ and $\pi=3$, showing the zero contour (black curve) and the baseline schedule $(0.08,0.80)$ (white circle). (b) Comparison of the numerically evaluated optimal margin $\sup_{0<\ell\le\lambda_0(\pi)}m(\ell)$ (solid) and the unoptimized margin $m(\lambda_0(\pi))$ (dashed) versus the control gain $\pi$.}
\label{fig:sensitivity}
\end{figure}

Finally, Fig.~\ref{fig:sensitivity} illustrates the schedule feasibility domain in the $(L_0,\nu)$ plane and the gain dependence of the stability margin. In Fig.~\ref{fig:sensitivity}(a) ($\beta=0.92$, $\pi=3$, $\lambda_0=5.14$), the shaded region depicts $\sup_{0<\ell\le5.14}m(\ell)>0$, the black curve marks the sufficient-condition boundary $\sup_{0<\ell\le5.14}m(\ell)=0$, and the white circle denotes the implemented schedule $(L_0,\nu)=(0.08,0.80)$, where $\sup_{0<\ell\le5.14}m(\ell)=m(5.14)\approx0.9224$ (rising to $1.0882$ when $\pi$ is large enough to admit $\ell^\star\approx8.066$). Along the slice $\nu=0.80$ ($\bar\lambda=0.86$, $\eta=0.80$), evaluating $L_0\in\{0.08,0.10,0.15,0.20\}$ (corresponding to rest-width bounds $h=L_0/\nu\in\{0.1000,0.1250,0.1875,0.2500\}$) gives $\sup_{0<\ell\le5.14}m(\ell)=(0.9224,\,0.5945,\,0.00283,\,-0.31455)$ and unconstrained-gain optimum $\sup_{\ell>0}m(\ell)=(1.0882,\,0.6279,\,0.00283,\,-0.31455)$, crossing the sufficient-condition boundary at $L_0\approx0.15034$ ($h\approx0.18792$). In Fig.~\ref{fig:sensitivity}(b), we compare the unoptimized margin $m(\lambda_0(\pi))$ obtained by fixing the reference kernel parameter to the full control-interval dissipation $\lambda_0(\pi)=2\pi-0.86$ (dashed curve) with the optimized margin $\varpi^*(\pi):=\sup_{0<\ell\le\lambda_0(\pi)}m(\ell)$ permitted by Theorem~\ref{thm:osc} (solid curve). If one restricts to $\ell=\lambda_0(\pi)$, then $m(\lambda_0(\pi))>0$ holds only on $1.278<\pi<12.422$, attains its maximum $1.0882$ at $\pi^\star\approx4.463$ (corresponding to $\ell^\star=\lambda_0(\pi^\star)\approx8.066$), and satisfies
\[
\lim_{\pi\to\infty}m(\lambda_0(\pi))
=\frac{\nu}{(L_0/\nu)^\beta\Gamma(1-\beta)}-\bar\lambda-\eta
\approx-1.105<0,
\]
because forcing the Volterra reference kernel parameter $\ell$ to grow with $\lambda_0(\pi)$ inflates the rest-interval penalty $(\ell+\bar\lambda)\ThetaB(\ell)$ in \eqref{eq:volterra}. By contrast, because Theorem~\ref{thm:osc} allows any comparison parameter $\ell\in(0,\lambda_0(\pi)]$, increasing $\pi$ expands the admissible interval $(0,\lambda_0(\pi)]$ and renders $\varpi^*(\pi)$ monotonically non-decreasing: for all $\pi\ge\pi^\star\approx4.463$, choosing $\ell=\ell^\star\approx8.066\le\lambda_0(\pi)$ guarantees a stability margin of at least $m(\ell^\star)\approx1.0882>0$ (which coincides with the numerically evaluated cumulative maximum $\sup_{0<\ell\le\lambda_0(\pi)}m(\ell)$ over the tested range in Fig.~\ref{fig:sensitivity}(b)). In particular, for the high-gain configuration $\pi_l=15$ ($\lambda_0=29.14$), while the naive choice $\ell=29.14$ gives $m(29.14)\approx-0.2798<0$, choosing $\ell=5.14$ recovers $m(5.14)\approx0.9224>0$ and choosing $\ell=\ell^\star\approx8.066$ certifies uniform Mittag--Leffler stability with margin $m(\ell^\star)\approx1.0882>0$ (and $\Upsilon_*(\ell^\star)=0.223457$), in agreement with the rapid decay of the fixed-memory L1 trajectory to $|Z_{\rm c}(25)|=8.18\times10^{-4}$ at $h=0.02$ ($8.23\times10^{-4}$ at $h=0.01$) in Fig.~\ref{fig:unstable-and-memory}(b).

\FloatBarrier
\clearpage
\section{Conclusion}\label{sec:conclusion}

In this paper, we have established a fixed-memory fractional pantograph Halanay inequality and applied it to the Mittag--Leffler stabilization and ultimate boundedness of multi-link fractional-order coupled systems under aperiodically intermittent control. By keeping the lower terminal of the Caputo derivative fixed at $t_0$, we derived the Halanay comparison theorem and its unweighted counterpart through a global Volterra comparison and a layer-cake estimate of the Mittag--Leffler kernel on the rest set, covering both $\Ew(t)^{-1}$-weighted ($\sigma>0$) and unweighted constant-coefficient ($\sigma=0$) pantograph delays. Combining this comparison framework with Kirchhoff's matrix-tree identity (and its equal-weight alternative for graphs without strong connectivity) yielded Lyapunov-type and coefficient-type theorems with explicit decay-rate and ultimate-bound formulas. Expressing the weighted stability margin in terms of the rest-width bound $h=L_0/\nu$ provides an explicit schedule feasibility threshold for the sufficient criterion, while retaining the free reference parameter $\ell\in(0,\min_l\alpha_l]$ ensures that any admissible certificate persists at higher feedback gains. Numerical simulations on coupled fractional pantograph oscillators demonstrated stabilization of a negative-damping network with a growing open-loop trajectory, verified the schedule feasibility boundary and high-gain margin behavior, tightened the ultimate bound via Young-parameter optimization, and illustrated the power-law tail preserved by the fixed-memory operator relative to switching-reset models.

\appendix
\section{Certified global enclosure for the dilation constant \texorpdfstring{$\kappa_\beta(\theta)$}{kappa\_beta(theta)}}\label{app:kappa-bound}

To certify the unweighted stability condition $\tilde m(\ell)>0$ in Corollary~\ref{cor:unweighted} and Remark~\ref{rem:network-unweighted} for $(\beta,\theta)=(0.92,0.75)$, we derive a rigorous global upper bound on $\kappa_\beta(\theta)=\sup_{y\ge0}\ML(-\theta^\beta y)/\ML(-y)$ by partitioning $[0,\infty)$ into $[0,Y]$ and $[Y,\infty)$ with $Y=15$.

On the tail $[Y,\infty)$, for $\beta\in(5/6,1)$ we set $c:=-\cos(\beta\pi)\in(\sqrt{3}/2,1)$ and $s^2:=\sin^2(\beta\pi)=1-c^2>0$. By the Stieltjes representation of $\ML(-y)$ \cite{kilbas2006,diethelm2010} after the substitution $r=s y^{1/\beta}$, for every $y>0$ one has
\[
y\ML(-y)=\frac{\sin(\beta\pi)}{\pi}\int_0^\infty\frac{r^{\beta-1}e^{-r}}{1-2c(r^\beta/y)+(r^\beta/y)^2}\,dr.
\]
Let $D(z):=1-2cz+z^2=(z-c)^2+s^2\ge s^2>0$ for $z\ge0$. From $(D(z)-1)^2\ge0$, we have $1/D(z)\ge 2-D(z)=1+2cz-z^2$ for all $z\ge0$. Combined with the exact algebraic identity
\[
\frac{1}{D(z)}
=1+2cz+(4c^2-1)z^2+\frac{2c(4c^2-2)z^3-(4c^2-1)z^4}{D(z)}
\]
and $4c^2-2>1>0$, we obtain the two-sided inequality
\[
1+2cz-z^2\le\frac{1}{D(z)}\le 1+2cz+(4c^2-1)z^2+\frac{2c(4c^2-2)}{s^2}z^3,\quad z\ge0.
\]
Integrating with $z=r^\beta/y$ and using $\frac{\sin(\beta\pi)}{\pi}\int_0^\infty r^{(k+1)\beta-1}e^{-r}\,dr=\frac{\Gamma((k+1)\beta)}{\Gamma(\beta)\Gamma(1-\beta)}$ gives, for all $y>0$,
\[
\frac{1+b_1 y^{-1}-M_2 y^{-2}}{\Gamma(1-\beta)}
\le y\ML(-y)\le
\frac{1+b_1 y^{-1}+b_2 y^{-2}+b_3 y^{-3}}{\Gamma(1-\beta)},
\]
where $b_1=2c\Gamma(2\beta)/\Gamma(\beta)\approx1.734065$, $M_2=\Gamma(3\beta)/\Gamma(\beta)\approx1.539977$, $b_2=(4c^2-1)M_2\approx4.238961$, and $b_3=2c(4c^2-2)\Gamma(4\beta)/\left[s^2\Gamma(\beta)\right]\approx212.419871$. Since $1+b_1 y^{-1}-M_2 y^{-2}\ge 1+y^{-1}(b_1-M_2/15)>1$ for all $y\ge Y=15$, one has
\begin{align*}
\frac{\ML(-\theta^\beta y)}{\ML(-y)}
&=\theta^{-\beta}\frac{(\theta^\beta y)\ML(-\theta^\beta y)}{y\ML(-y)}
\le\theta^{-\beta}\frac{1+b_1(\theta^\beta y)^{-1}+b_2(\theta^\beta y)^{-2}+b_3(\theta^\beta y)^{-3}}{1+b_1 y^{-1}-M_2 y^{-2}}\\
&\le\theta^{-\beta}\left[1+b_1(\theta^{-\beta}-1)Y^{-1}+\left(b_2\theta^{-2\beta}+M_2\right)Y^{-2}+b_3(\theta^\beta Y)^{-3}\right]
\approx1.580660.
\end{align*}

On the compact interval $[0,15]$, since $y\mapsto\ML(-y)$ is positive and strictly decreasing by Lemma~\ref{lem:kernel-properties}, on every subinterval $[y_k,y_{k+1}]$ of the uniform partition $y_k=15u_k$ with $u_k=k/M$ ($M=60{,}000$, step $2.5\times10^{-4}$) one has
\[
\sup_{y\in[y_k,y_{k+1}]}\frac{\ML(-\theta^\beta y)}{\ML(-y)}
\le\frac{\ML(-\theta^\beta y_k)}{\ML(-y_{k+1})}.
\]
To eliminate floating-point cancellation on $[0,15]$, we truncate the alternating power series $\ML(-15u_k)=\sum_{n=0}^{K-1}(-1)^n A_n u_k^n+R_K(15u_k)$ at $K=90$, where $A_n=15^n/\Gamma(\beta n+1)$. By log-convexity of the gamma function, the ratio $A_{n+1}/A_n$ decreases with $n$. Since $A_{91}/A_{90}<0.256$, the alternating-series remainder satisfies $|R_{90}(15u)|\le A_{90}<4.4\times10^{-19}$ for every $u\in[0,1]$ (and similarly for $\ML(-15\theta^\beta u_k)$ with $B_n=(15\theta^\beta)^n/\Gamma(\beta n+1)\le A_n$). The standalone verification script \texttt{anc/verify\_kappa.py} (executed via \texttt{python3 anc/verify\_kappa.py}) constructs outward-rounded 50-digit interval enclosures (\texttt{mpmath.iv}) for all $180$ series coefficients $A_n,B_n$ at fixed-point integer scale $B=10^{20}$ and propagates exact integer bounds for $u_k^n\in[0,1]$ across $0\le k\le M$. This computation establishes $\max_{0\le k<M}\ML(-\theta^\beta y_k)/\ML(-y_{k+1})\le1.667991277$, while outward-rounded evaluation at $y_{16377}=4.09425$ gives $\kappa_{0.92}(0.75)\ge1.667796056$ and the Stieltjes tail estimate gives $1.580660$ on $[15,\infty)$. Combining both regions certifies the global enclosure
\[
1.66779\le\kappa_{0.92}(0.75)\le1.66800.
\]

\section*{Declaration of competing interests}

The author declares no known competing financial interests or personal relationships that could have appeared to influence the work reported in this paper.

\end{document}